\documentclass[10pt]{article}
 
\usepackage{cancel}

\renewcommand{\:}{\colon} 

\usepackage[pagebackref, colorlinks=true,linkcolor=magenta,citecolor=blue]{hyperref}
\usepackage{amssymb}
\usepackage{amsmath}
\usepackage{mathtools}
\usepackage{float}
\usepackage{enumerate}
\usepackage{color}
\usepackage{comment}

\usepackage{amsmath}
\usepackage{latexsym}
\usepackage{amssymb}

\usepackage{amsthm}

\font\tengoth=eufm10 at 10pt
\font\sevengoth=eufm7 at 6pt
\newfam\gothfam
\textfont\gothfam=\tengoth
\scriptfont\gothfam=\sevengoth

\newcommand{\fN}{{\mathfrak N}}

\newcommand{\fS}{{\mathfrak S}}

\newcommand{\fU}{{\mathfrak U}}

\newcommand{\ff}{{\mathfrak f}}

\renewcommand{\:}{\colon}
\newcommand{\1}{\mathbf{1}}

\newcommand{\cD}{\mathcal{D}}
\newcommand{\cE}{\mathcal{E}}
\newcommand{\cF}{\mathcal{F}}

\newcommand{\cH}{\mathcal{H}}
\newcommand{\cK}{\mathcal{K}}

\newcommand{\cM}{\mathcal{M}}
\newcommand{\cN}{\mathcal{N}}

\newcommand{\eset}{\emptyset}

\newcommand{\subeq}{\subseteq}
\newcommand{\supeq}{\supseteq}

\newcommand{\N}{{\mathbb N}}
\newcommand{\Z}{{\mathbb Z}}
\newcommand{\R}{{\mathbb R}}
\newcommand{\C}{{\mathbb C}}

\newcommand{\K}{{\mathbb K}}

\newcommand{\T}{{\mathbb T}}

\renewcommand{\hat}{\widehat}

\renewcommand{\tilde}{\widetilde}

\newcommand{\OO}{\mathop{\rm O{}}\nolimits}

\newcommand{\U}{\mathop{\rm U{}}\nolimits}

\renewcommand{\Re}{\mathop{{\rm Re}}\nolimits}

\newcommand{\Aut}{\mathop{{\rm Aut}}\nolimits}

\renewcommand{\dim}{\mathop{{\rm dim}}\nolimits}

\newcommand{\sgn}{\mathop{{\rm sgn}}\nolimits}

\newcommand{\nin}{\noindent} 
\newcommand{\oline}{\overline}

\newcommand{\la}{\langle}
\newcommand{\ra}{\rangle}

\newcommand{\res}{\vert}

\newcommand{\spann}{{\rm span}}

\newcommand{\ssssarr}{\hbox to 15pt{\rightarrowfill}}
\newcommand{\sssarr}{\hbox to 20pt{\rightarrowfill}}
\newcommand{\ssarr}{\hbox to 30pt{\rightarrowfill}}
\newcommand{\sarr}{\hbox to 40pt{\rightarrowfill}}
\newcommand{\arr}{\hbox to 60pt{\rightarrowfill}}
\newcommand{\larr}{\hbox to 60pt{\leftarrowfill}}
\newcommand{\Arr}{\hbox to 80pt{\rightarrowfill}}

\def\theoremname{Theorem}
\def\propositionname{Proposition}
\def\corollaryname{Corollary}
\def\lemmaname{Lemma}
\def\remarkname{Remark}
\def\conjecturename{Conjecture} 

\def\definitionname{Definition}
\def\exercisename{Exercise}
\def\examplename{Example}
\def\examplesname{Examples}
\def\problemname{Problem}
\def\problemsname{Problems}

\def\satzname{Satz} 
\def\koroname{Korollar}
\def\folgname{Folgerung}
\def\bemerkname{Bemerkung}
\def\aufgname{Aufgabe}

\def\beisname{Beispiel}
\def\beissname{Beispiele}
\def\bewname{Beweis}

\def\@thmcounter#1{\noexpand\arabic{#1}}
\def\@thmcountersep{}
\def\@begintheorem#1#2{\it \trivlist \item[\hskip 
\labelsep{\bf #1\ #2.\quad}]}
\def\@opargbegintheorem#1#2#3{\it \trivlist
      \item[\hskip \labelsep{\bf #1\ #2.\quad{\rm #3}}]}
\makeatother
\newtheorem{theor}{\theoremname}[section]
\newtheorem{propo}[theor]{\propositionname}
\newtheorem{coro}[theor]{\corollaryname}
\newtheorem{lemm}[theor]{\lemmaname}

\newenvironment{thm}{\begin{theor}\it}{\end{theor}}
\newenvironment{theorem}{\begin{theor}\it}{\end{theor}}

\newenvironment{prop}{\begin{propo}\it}{\end{propo}}

\newenvironment{cor}{\begin{coro}\it}{\end{coro}}

\newenvironment{lem}{\begin{lemm}\it}{\end{lemm}}
\newenvironment{lemma}{\begin{lemm}\it}{\end{lemm}}

\newtheorem{rema}[theor]{\remarkname}

\newenvironment{remark}{\begin{rema}\rm}{\end{rema}}
\newenvironment{rem}{\begin{rema}\rm}{\end{rema}}

\newtheorem{stepnow}[theor]{}

\newtheorem{defin}[theor]{\definitionname} 

\newenvironment{definition}{\begin{defin}\rm}{\end{defin}}
\newenvironment{defn}{\begin{defin}\rm}{\end{defin}}

\newtheorem{exerc}{\exercisename}[section]

\newtheorem{exa}[theor]{\examplename}

\newenvironment{example}{\begin{exa}\rm}{\end{exa}}
\newenvironment{ex}{\begin{exa}\rm}{\end{exa}}

\newtheorem{exas}[theor]{\examplesname}

\newtheorem{conj}[theor]{\conjecturename}

\newtheorem{pro}[theor]{\problemname}

\newtheorem{prs}[theor]{\problemsname}

\newtheorem{aufg}{\aufgname}[section]

\newenvironment{prf}{\begin{proof}}{\end{proof}}
 
\newcommand{\pmat}[1]{\begin{pmatrix} #1 \end{pmatrix}}

{\hfill\qed\end{trivlist}}

\newenvironment{beweis*}{\begin{trivlist}\item[\hskip%
\labelsep{\bf\bewname.\quad}]}%
{\end{trivlist}}

\newtheorem{satzn}[theor]{\satzname}

\newtheorem{koro}[theor]{\koroname}

\newtheorem{folg}[theor]{\folgname}

\newtheorem{bem}[theor]{\bemerkname}

\newtheorem{aufgn}[theor]{\aufgname}

\newtheorem{beis}[theor]{\beisname}

\newtheorem{beiss}[theor]{\beissname}

\numberwithin{equation}{section}

\newcommand{\sV}{{\tt V}}
\newcommand{\sW}{{\tt W}}

\renewcommand{\phi}{\varphi}

\newcommand{\Stand}{\mathop{{\rm Stand}}\nolimits}

\newcommand\be{{\bf{e}}}
\newcommand\D{{\mathbb{D}}}
\newcommand\fM{{\mathfrak{M}}}
\newcommand\Id{{\mathrm{id}}}  

\DeclarePairedDelimiterX\braket[2]{\langle}{\rangle}{#1 \delimsize\vert #2}

\renewcommand{\phi}{\varphi}
\renewcommand{\epsilon}{\varepsilon}

\begin{document} 


\title{\vspace{-0.9cm} Unitary one-parameter groups and inclusions of\\standard subspaces in the Lax--Phillips picture\\
} 
\author{Maria Stella Adamo$^1$, Karl-Hermann Neeb$^2$, Jonas Schober$^3$
\\
\\
{\small $^1$Kyoto University, Kyoto, Japan}
\\   
{\small $^2$Friedrich-Alexander-University, Erlangen-Nürnberg, Germany}
\\   
{\small $^3$Brigham Young University, Provo, Utah, USA}
}

\maketitle

\abstract
Using real and complex versions of the Lax--Phillips Theorem, we derive Beurling--Lax type characterizations of semi-outgoing subspaces in the corresponding \(L^2\)-models. We establish a one-to-one correspondence between
non-degenerate positive standard pairs and real outgoing triples, and
use it to show that Borchers' Theorem and the Longo--Witten result on
inclusions of standard subspaces are equivalent, respectively, to the
real Lax--Phillips and Beurling--Lax Theorems. In this setting, positivity
of the infinitesimal generator allows us to recover the complex structure
on the real \(L^2\)-model space via polar decomposition, given that this structure
is not specified by the real Lax--Phillips Theorem. Without this positivity
assumption, we classify the spectral types of outgoing one-parameter semigroups of
unitary endomorphisms of standard subspaces using a normal form for complex
structures commuting with the underlying one-parameter group. We also
observe that every standard subspace gives rise to a real maximally
strictly reflection positive Hilbert space. Given such a reflection
positive Hilbert space, we prove that every compatible complex structure
makes the positive subspace standard, and we characterize when the
resulting modular conjugation coincides with the reflection.

\tableofcontents

\section{Introduction} 
\label{sec:1}

Standard subspaces are closed real subspaces of a complex Hilbert space, possessing a modular operator and conjugation analogous to those of a von Neumann algebra possessing a cyclic and separating vacuum vector. In this case, the Tomita-Takesaki Theorem states that the modular group of a von Neumann algebra $\mathcal{M}$ acts by automorphisms of the algebra, while the modular conjugation maps it onto its commutant. Assuming the Bisognano-Wichmann property, the modular data encode relevant symmetries for nets of von Neumann algebras in Algebraic Quantum Field Theory (AQFT). For standard subspaces, the modular operator and conjugation define an anti-unitary representation of the multiplicative group of real numbers, cf. \cite{BGL02,NO17}.

Due to their versatility, standard subspaces appear in diverse contexts. Originally, they are one-particle spaces yielding free theories through second quantization, e.g., in \cite{BGL02}, and they are used to investigate other physical quantities like entropy, e.g., \cite{CLR20}. On the other hand, standard subspaces are investigated from a mathematical point of view, e.g., in \cite{CL25}.

A positive standard pair consists of a standard subspace and a unitary one-parameter group with positive generator that preserves the standard subspace for positive times. Its unitary endomorphisms commuting with the group are used to develop localization theory as in~\cite{LL15}. Moreover, their operator-algebraic counterparts, also known as the Longo--Witten endomorphisms, are used in~\cite{Ta12} to construct wedge-local interacting massive quantum field theory models in two dimensions from chiral conformal nets. 

Standard subspaces are naturally connected to reflection positivity, a central axiom in the Osterwalder--Schrader reconstruction of quantum field theory in the Wightman formalism starting from Euclidean n-point functions, cf. \cite{OS73,OS75} and \cite{AMT24} for the case of two-dimensional conformal field theories, \cite{AGT23,AGT25} for constructions in the Wightman and AQFT formalism.

Reflection positivity can be investigated from the Lie group representation theory perspective, where the duality between Euclidean and relativistic theory can be traced in the duality between representations of the Euclidean motion group and the Poincar\'{e} symmetry group in the Minkowski space-time, cf. \cite{NO18}. From a representation theory perspective, normal form results have already played a pivotal role in our work in the investigation of reflection positivity (Definition~\ref{def:refPos}) for representations of the groups $\R,\T$ and $\Z$ (\cite{ANS22, ANS25, Sch26}). 
  In particular, for the real line $\R$, the Lax--Phillips Theorem (Theorem~\ref{thm:LP}) is used to find realizations by
  translations on $L^2$-spaces and to investigate their reflection positivity.
A source of reflection positive representations is given by reflection positive functions through a GNS-like construction \cite{NO18}, used in \cite{ANS25} to investigate the case of the circle group $\mathbb{T}_{\beta}:=\mathbb{R}/\beta\mathbb{Z}$. Reflection positive functions on $\mathbb{T}_{\beta}$ correspond to positive definite functions on the real line $\mathbb{R}$ satisfying the $\beta$-KMS condition. As shown in \cite{NO19}, such functions on $\mathbb{R}$ are represented through the modular group of a standard subspace, highlighting a strong connection between reflection positivity for representations of groups, normal forms and standard subspaces.

In the context of standard subspaces, Borchers' Theorem describes the conjugate action of the modular operators $(\Delta_\sV,J_\sV)$ of a standard subspace $\sV$ (see Definition~\ref{def:stand}), which is invariant under the action of a strongly continuous unitary one-parameter semigroup $U_t$ with positive (or negative) generator. Using the representation theory of the affine group, we find a concrete characterization of $\sV$ and $U$ on an $L^2$-space, thus providing a normal
form for invariant standard subspaces. 

For the above reasons, it is natural to explore the relation between the Lax--Phillips Theorem for invariant subspaces and Borchers' Theorem for invariant {\it standard} subspaces. Comparing these contexts, we note that, in the Lax--Phillips Theorem one considers {\it outgoing} triples, encoding 
a complex Hilbert space and a complex subspace invariant under a
unitary one-parameter semigroup satisfying certain requirements,
while invariant standard subspaces are real subspaces of a complex Hilbert space. The present work builds a bridge between these two settings 
  and establishes interesting analogies  
between various results on both sides.

In view of the Lax--Phillips Theorem, our key object of study throughout this paper will be the so-called {\it outgoing triples} $(\mathcal{E},\mathcal{E}_+,U)$. More concretely, let $\mathcal{E}$ be a real/complex Hilbert space, and let $\mathcal{E}_+$ be a closed subspace in $\mathcal{E}$.
Suppose that $\mathcal{E}_+$ is invariant under the unitary one-parameter group $U_t$ for $t\geq0$. We call the triple $(\mathcal{E},\mathcal{E}_+,U_t)$ {\it outgoing} if the two 
subspaces
\[ \cE_\infty
  := \displaystyle \bigcap_{t>0} U_t\cE_+
\quad \mbox{ and } \quad 
\cE_{-\infty}
:= \displaystyle \bigcap_{t>0} U_{-t}\cE_+^\bot\]
are trivial (Definition~\ref{def:outgoing}). Such a situation can always be obtained after splitting off the subspaces \(\cE_\infty\) and \(\cE_{-\infty}\) on which \(U\) acts by isometries.

Using a spectral version of the Lax--Phillips Theorem obtained by Fourier transform, complex outgoing triples are equivalent to triples of the form $\left(L^2(\mathbb{R},\mathcal{N}),H^2(\mathbb{C}_+,\mathcal{N}),S\right)$, where $\mathcal{N}$ is a complex Hilbert space, \(H^2(\mathbb{C}_+,\mathcal{N})\) is the  $\cN$-valued Hardy space on the upper half plane $\C_+$ (Definition~\ref{def:HardyP}),
and $(S_t f)(x) = e^{itx}f(x)$ for $t\in\mathbb{R}$ (Corollary \ref{cor:LaxPhillipsComplex}). Similarly, real outgoing triples are of the form $\left(L^2(\mathbb{R},\mathcal{N}_{\mathbb{C}})^{\sharp},H^2(\mathbb{C}_+,\mathcal{N}_{\mathbb{C}})^{\sharp},S^\sharp\right)$
(Corollary~\ref{cor:LPReal}) with $\mathcal{N}_{\mathbb{C}}$
being the complexification of a real Hilbert space $\mathcal{N}$,
$f^\sharp(x) = J_\cN f(-x)$ with the canonical conjugation
$J_\cN$ of $\cN_\C$ from \eqref{def:JcN},  and $S^\sharp_t$ is the restriction of $S_t$ to the subspace of $\sharp$-fixed points.
Both the complex and the real representation are unique up to unitary isomorphism on $\mathcal{N}$. The original version of the Lax--Phillips Theorem is formulated for complex outgoing triples (see \cite[Thm.~1]{LP64}, \cite[Thm.~4.4.1]{NO18}). 
A version for real outgoing triples can be found in \cite[Thm.~3.3]{Fr20} and \cite[Thm.~1.1.4]{Sch26}. 

We use the Lax--Phillips Theorem to obtain variants of the Beurling--Lax Theorem (Theorems~\ref{thm:BeurGen} and \ref{thm:BeurGenReal} and Corollaries \ref{cor:BeurlingComplex} and \ref{cor:BeurlingReal}), describing outgoing subspaces
of $L^2$, invariant under the shift one-parameter group $S_t$ for $t\geq0$, as images of an $H^2$-space under multiplication operators by a rigid function
(Definition~\ref{def:rigid}). We later generalize these results from the upper half plane \(\C_+\) to general proper simply connected domains in $\C$
(Theorem~\ref{thm:HalmosGeneral}). 

We next explore the connection between these results and the theory of standard subspaces. Given a real outgoing triple $(\mathcal{E},\mathcal{E}_+,U)$, we show that \(\cE_+\) becomes a standard subspace in the complex Hilbert space \(\cE_I\), where \(I\) is the complex structure obtained by polar decomposition $\delta U=I|\delta U|$ of the skew-adjoint infinitesimal generator $\delta U$ of~$U$. This construction yields a one-to-one correspondence between real outgoing triples and non-degenerate positive standard pairs (Corollary~\ref{cor:outStandPair}). We use this fact and the representation theory of the affine group to show that Borchers' Theorem can be used to prove the Lax--Phillips Theorem and vice versa. Using similar techniques, we also show that a version of the Beurling--Lax Theorem is equivalent to a result by Longo--Witten (Proposition~\ref{prop:Longo}, \cite[Prop.~2.7]{LW11}), classifying standard subspaces $\sW \subeq \sV$ invariant under some unitary one-parameter semigroup. 

In order to interpret triples \((\cH,\sV,U)\) of a standard subspace \(\sV \subeq \cH\) invariant under the semigroup \((U_t)_{t \geq 0}\) as real outgoing triples, we have to forget the complex structure on \(\cH\), considering it as a real Hilbert space $\cH^\R$, on which \((U_t)_{t \in \R}\) defines
  a one-parameter group of
  orthogonal operators. Only those orthogonal complex structures $I$,
  commuting with the $U_t$, for which the operator
  $I \delta U$ is positive or negative, can be recovered
through polar decomposition as described above. In the general case, to reverse this process, given a real outgoing triple \((\cE,\cE_+,U)\), we have to understand, for which orthogonal
  complex structures \(I\) on \(\cE\), commuting with
  \((U_t)_{t \in \R}\), the subspace  \(\cE_+\) is a standard subspace
  in the complex Hilbert space \(\cE_I\), specified by the complex
  structure $I$ on $\cE$.

With the real outgoing triple $(\mathcal{E},\mathcal{E}_+,U)$ realized by the real Lax--Phillips Theorem as $\left(L^2(\mathbb{R},\mathcal{N}_{\mathbb{C}})^{\sharp},H^2(\mathbb{C}_+,\mathcal{N}_{\mathbb{C}})^{\sharp},S^\sharp\right)$ for some real Hilbert space $\mathcal{N}$, we investigate which complex structures $I$ on \(L^2(\mathbb{R},\mathcal{N}_{\mathbb{C}})^{\sharp}\) turn $S^\sharp$ into a unitary one-parameter group on the complex Hilbert space $L^2(\mathbb{R},\mathcal{N}_{\mathbb{C}})^{\sharp}_I$. In Theorem~\ref{thm:classif}, we provide a normal form (up to conjugation) for such structures $I$. Our characterization depends on a measurable partition \(\R = X_0 \dot\cup X_1 \dot\cup \cdots \dot\cup X_\infty\) such that
\[\cE_I \cong 
\bigoplus_{n \in \N \cup \{\infty\}} L^2(X_n, \cK_n),\]
where \(\cK_n \subeq \cN_\C\) are complex subspaces of dimension \(n\).

Among these complex structures, we investigate those structures $I$ such that $H^2(\mathbb{C}_+,\mathcal{N}_{\mathbb{C}})^{\sharp}$ is standard in $L^2(\mathbb{R},\mathcal{N}_{\mathbb{C}})^{\sharp}_I$. In Theorem~\ref{thm:standclassif} we show that, under some extra assumption, standardness of $H^2(\mathbb{C}_+,\mathcal{N}_{\mathbb{C}})^{\sharp}$ is equivalent to requiring that the family of subspaces $\cK_j$ has trivial total intersection. In Theorem~\ref{thm:spectypeclassif}, we show that this triviality condition can be realized for each possible choice of spectral type, i.e., for each possible choice of a partition and subspaces \((\cK_n)_{n \in \N \cup \{\infty\}}\) as above. Thus, for each spectral type, there exists a complex structure $I$ of this type such that $S^\sharp$ becomes a unitary one-parameter group and $H^2(\mathbb{C}_+,\mathcal{N}_{\mathbb{C}})^{\sharp}$ a standard subspace in $L^2(\mathbb{R},\mathcal{N}_{\mathbb{C}})^{\sharp}_I$.

\vspace{0.19cm}

\noindent\textbf{Structure of the paper.} 
In Section~\ref{sec:2}, we present results based on the Lax--Phillips Theorem. In Section~\ref{sec:compl}, we introduce some general notation for real and complex Hilbert spaces that we employ throughout the paper. In Section~\ref{sec:LP}, we introduce outgoing triples, recall the Lax--Phillips Theorem in its complex and real versions as well as its spectral versions and present some useful consequences on the characterization of outgoing triples.
In Section~\ref{sec:BL}, we provide a characterization of outgoing subspaces of \(L^2\), namely real and complex variants of the Beurling--Lax Theorem (Theorems~\ref{thm:BeurGen} and \ref{thm:BeurGenReal} and Corollaries \ref{cor:BeurlingComplex} and \ref{cor:BeurlingReal}). Using the Riemann Mapping Theorem, we
then generalize these results to a version of the Beurling--Lax Theorem for 
simply connected proper domains (Theorem \ref{thm:HalmosGeneral}). In Section~\ref{sec:ConStand}, we describe the equivalence between Borchers' Theorem and the Lax--Phillips Theorem and between the Beurling--Lax Theorem and the Longo--Witten result \cite[Prop.~2.7]{LW11}.

In Section~\ref{sec:ComplStr} we investigate complex structures. In Section~\ref{sec:compStr}, we provide a characterization of complex structures on \(L^2\) for which  \(S^\sharp\) is a unitary one-parameter group.
In Section~\ref{sec:compStrStand}, we then identify those orthogonal complex structures for which the Hardy space \(H^2\) is standard. We conclude this paper with
some general observations relating complex structures
to reflection positive Hilbert spaces in   Section~\ref{sec:compStrGen}.

In the appendices, we formulate useful facts regarding vector-valued \(L^p\)-spaces, Hardy spaces and representation theory.

\nin {\bf Notation:} 
\begin{itemize}
\item We write $\R_+ = (0,\infty)$ (right half line), 
$\C_\pm = \R \pm i \R_+$ (upper/lower half plane).
\item $\T = \{ z \in \C: |z| = 1\}\subeq \C^\times$ is the 
circle group.
\item For $w\in \C$, we write $e_w(z) := e^{zw}$ for the corresponding exponential 
function on $\C$.
\item Given a set \(X\) and a map \(J: X \to X\), we define \(X^J \coloneqq \{x \in X: J(x) = x\}\).
\item For a complex Hilbert space $\cH$, we write $\cH^\R$ for the
  underlying real Hilbert space. 
\item For an orthogonal complex structure $I$ on the real Hilbert space
  $\cE$, we write $\cE_I$ for the complex Hilbert space structure on
  $\cE$, specified by $I$.
\end{itemize}

\noindent \textbf{Acknowledgement:} MSA is grateful to Roberto Longo for suggesting the research question regarding the equivalence between a real version of the Beurling--Lax Theorem and a result in \cite{LW11}, which is established in this manuscript. MSA is currently supported by the Grant-in-Aid for Research Activity Start-up (Kakenki) n. 26K24486. Part of this work has been carried out while MSA was a Humboldt Research Fellow supported by the Alexander von Humboldt Foundation, a JSPS International Research Fellow, receiving support by the Grant-in-Aid Kakenhi n. 22F21312, during her stay at the Mathematisches Forschungsinstitut Oberwolfach as a Oberwolfach Leibniz Fellow working on projects entitled ``Beurling-Lax type theorems and their connection with standard subspaces in Algebraic QFT'' and ``Reflection positive representations and standard subspaces in algebraic QFT'', and while a postdoc at the University of Rome ``Tor Vergata'' supported by the ERC Advanced Grant no. 669240 QUEST ``Quantum Algebraic Structures and Models''.  Furthermore, MSA was supported by the University of Rome “Tor Vergata” funding scheme “Beyond Borders” CUP E84I19002200005, and is partially supported by GNAMPA–INdAM. MSA gratefully acknowledges the hospitality of the Department of Mathematics at Brigham Young University (Provo, Utah, USA), where part of this research was carried on.

KHN  is supported by the DFG grant  Ne 413/10-2, 
  ``Nets of standard subspaces on ordered symmetric spaces''.

JS acknowledges the support received during his postdoctoral stay at the Instituto de Investigaciones en Matemáticas Aplicadas y en Sistemas at the National Autonomous University of Mexico in Mexico City by the UNAM Postdoctoral Program (POSDOC). He further acknowledges the support received during the latter part of this work by Brigham Young University and its sponsoring institution, The Church of Jesus Christ of Latter-day Saints.
\medskip

\noindent \textbf{Use of AI:} 
AI and the ChatGPT workspace for Academic Research by OpenAI were used for language editing, to revise the abstract and introduction for clarity and grammar, as well as for checking mathematical consistency and for mathematical proofreading in the final stages. AI was not used to generate any mathematical arguments nor structure of the paper, entirely developed by the authors.

\section{The Lax--Phillips Theorem and its Consequences}
\label{sec:2}

In this section, we introduce (semi-)outgoing triples and present the Lax--Phillips Theorem which classifies them up to unitary equivalence. We describe how this theorem can be used to obtain Beurling--Lax type theorems. Finally, we relate these results to standard subspaces, especially the works by Borchers and Longo--Witten. In this section, we frequently use various real and complex \(L^p\)-spaces, which is why we start with some general notation on Hilbert spaces that are used throughout the rest of this paper.

\subsection{Real and Complex Hilbert Spaces}\label{sec:compl}
  In this subsection, we discuss the passage between
  real and complex  Hilbert spaces, mainly to fix notation.
  We use the notation $\U(\cH)$ for the unitary group
  (bijective linear isometries) for real and complex spaces,
  but in the real case we also write $\OO(\cH)$ for the group of 
  orthogonal operators on \(\cH\). Scalar products are denoted by 
\[\braket*{v}{w}_\cH, \qquad v,w \in \cH,\]
and on complex Hilbert spaces they are linear in the second and anti-linear
in the first argument.

Any complex Hilbert space $\cH$ is a real Hilbert space $\cH^\R$,
on which the scalar product is
\[\braket*{v}{w}_{\cH^\R} = \Re \,\braket*{v}{w}_\cH.\] 

If $\cE$ is a  real Hilbert space, then
$\cE_\C$ denotes the complex Hilbert space $\C \otimes_\R \cE$
(the complexification of $\cE$), on which the scalar product
is specified by sesquilinear extension of the scalar product on \(\cE\). Then
complex conjugation 
\begin{equation}\label{def:JcN}
  J_\cE: \cE_\C \to \cE_\C, \quad z \otimes \xi \mapsto
  \oline z \otimes \xi
\end{equation}
defines a {\it conjugation} on $\cE_\C$, i.e., an antilinear
isometric involution. 

To turn $\cE$ itself into a complex Hilbert space, we need an
orthogonal complex structure $I \in \OO(\cE)$.
We then write $\cE_I$ for the complex Hilbert space on
which the scalar product is specified by
\[ \braket*{v}{w}_{\cE_I} := \braket*{v}{w}_\cE - i \braket*{v}{Iw}_\cE.\]

From now on, we always assume that the Hilbert spaces we consider are separable without explicitly stating so. Given a real or complex Hilbert space \(\cH\),
we are in particular interested in the spaces \(L^2(\R,\cH)\) and \(L^\infty(\R,B(\cH))\) (see Definition~\ref{def:Lp}). The latter acts on the former by multiplication operators defined as follows:
\begin{definition}
Let \(\cH\) be a separable Hilbert space over \(\K = \R,\C\).
\begin{enumerate}[\rm (a)]
\item Given a function \(g \in L^\infty(\R,\K)\) or \(g \in L^\infty(\R,B(\cH))\), we define the multiplication operator \(M_g \in B(L^2(\R,\cH))\) by
  \[(M_g f)(x) \coloneqq g(x)f(x) \quad \mbox{ for } \quad
    f \in L^2(\R,\cH), x \in \R.\]
\item Given a measurable subset \(X \subeq \R\), we consider the indicator function $\1_X \in L^\infty(\R,\K)$, defined by
\[\1_X(x) \coloneqq \begin{cases} 1 & \text{if } x \in X \\ 0 & \text{if } x \notin X.\end{cases}\]
\item If \(\K = \C\), we write \(L^\infty(\R,\T)\) for the set of all \(g \in L^\infty(\R,\C)\) for which \(g(x) \in \T\) for almost every \(x \in \R\). Similarly, we write \(L^\infty(\R,\U(\cH))\) for the set of all \(g \in L^\infty(\R,B(\cH))\) for which \(g(x) \in \U(\cH)\) for almost every \(x \in \R\). In particular, for \(g \in L^\infty(\R,\T)\) or \(g \in L^\infty(\R,\U(\cH))\), we get \({M_g \in \U\left(L^2(\R,\cH)\right)}\).
\end{enumerate}
\end{definition}

\subsection{Complex and Real Versions of the Lax--Phillips Theorem}\label{sec:LP}
In this subsection, we recall complex and real versions of the Lax--Phillips Theorem providing normal forms for (semi-)outgoing triples up to unitary equivalence of the multiplicity space. We start with the definition:

\begin{defn}\label{def:outgoing}(\cite[Chap.~II]{LP64})
Let $(U_t)_{t \in \R}$ be a strongly continuous unitary one-parameter group 
on a real/complex Hilbert space $\cE$, and $\cE_+$ be a closed subspace with
\[U_t \cE_+ \subeq \cE_+ \qquad \mbox{ for }\quad t \geq 0.\]
We consider the subspaces 
\[ \cE_\infty
  := \displaystyle \bigcap_{t>0} U_t\cE_+
  = \displaystyle \bigcap_{t\in \R} U_t\cE_+ 
\quad \mbox{ and } \quad 
\cE_{-\infty}
:= \displaystyle \bigcap_{t>0} U_{-t}\cE_+^\bot 
= \displaystyle \bigcap_{t\in \R} U_t\cE_+^\bot.\] 
Notice that the families $U_t \cE_+$ and $U_{-t} \cE_+^\bot$ are both 
decreasing as \(t \to \infty\) and that
\[\cE_{-\infty} = \big(\bigcup_{t \in \R} U_t \cE_+\big)^\bot.\]
We call $(\cE,\cE_+,U)$ {\it semi-outgoing} if $\cE_\infty = \{0\}$ and {\it outgoing} if $\cE_\infty = \cE_{-\infty} = \{0\}$. If the Hilbert space \(\cE\) and the one-parameter group \(U\) are clear from the context, we sometimes, by abuse of notation, call the subspace \(\cE_+\) (semi-)outgoing.

Two outgoing triples \((\cE,\cE_+,U)\) and \((\cE',\cE_+',U')\)
are said to be {\it equivalent} if there exists a unitary operator \(\psi: \cE \to \cE'\) such that
\[\psi(\cE_+) = \cE_+' \qquad \text{and} \qquad \psi \circ U_t = U_t' \circ \psi \quad \mbox{ for }  t \in \R.\]
Then $\psi$ is said to be
an \textit{isomorphism between \((\cE,\cE_+,U)\) and \((\cE',\cE_+',U')\)}.
\end{defn}

\begin{rem}
By definition, a triple \((\cE,\cE_+,U)\) is outgoing if and only if both \((\cE,\cE_+,U)\) and \((\cE,\cE_+^\perp,\check U)\) are semi-outgoing, where \(\check U_t \coloneqq U_{-t}\), \(t \in \R\).
\end{rem}

In general, we have a $U$-invariant orthogonal direct sum
\[   \cE = \cE_{-\infty} \oplus \cE_{\rm out} \oplus \cE_{\infty},\] 
where $\cE_\infty \subeq \cE_+ \subeq \cE_{-\infty}^\bot$. Then, setting
$\cE_{{\rm out},+} := \cE_+ \cap \cE_{\rm out}$, the triple \((\cE_{\rm out},\cE_{{\rm out},+},U\res_{\cE_{\rm out}})\) is outgoing. Therefore the triples 
$(\cE,\cE_+,U)$ are classified by three pieces of data: 
the two unitary one-parameter groups on $\cE_{-\infty}$ and $\cE_\infty$ 
and the outgoing triple $(\cE_{\rm out}, \cE_{{\rm out},+},U\res_{\cE_{\rm out}})$. 
Orthogonal one-parameter groups are classified in terms of symmetric spectral measures (\cite[\S 6, Thm.~10]{Nel69}, \cite{Ha57}). For outgoing triples, the Lax--Phillips Theorem 
below provides a normal form and, thus, a classification. The complex version of the following 
Lax--Phillips Theorem (\cite[Thm.~1]{LP64}, \cite[Thm.~4.4.1]{NO18}) 
is classical. For the real version, we refer to \cite[Thm.~1.1.4]{Sch26} and \cite[Thm.~3.3]{Fr20}. 

\begin{thm}{\rm \textbf{(Lax--Phillips Theorem)}} \label{thm:LP}
  Let $\cE$ be a real/complex Hilbert space.
  Then, a closed subspace $\cE_+ \subeq \cE$ is outgoing for
  a unitary one-parameter group $(U_t)_{t \in \R}$,
  if and only if there exists a real/complex Hilbert space $\cN$ such that 
  \((\cE,\cE_+,U)\) is equivalent to the triple
  \[ (L^2 (\R ,\cN),L^2(\R_+,\cN), W),\] 
where \(W\) acts by the translations $(W_tf)(x)=f(x-t)$. This representation
is unique up to a linear isometric isomorphism of~$\cN$.
\end{thm}

The following corollary shows that, fixing a Hilbert space \(\cE\) and a unitary one-parameter group \(U\) on \(\cE\), there is, up to equivalence, only one possible choice of a subspace \(\cE_+\) such that \((\cE,\cE_+,U)\) is outgoing.

\begin{cor}\label{cor:IndependentFromSubspace}{\rm (cf. \cite[Thm.~2.3.6]{Sch23})}
  Let \(U\) be a unitary one-parameter group on
  the Hilbert space  \(\cE\), and let 
  \(\cE_+,\cE_+' \subeq~\cE\) be two closed subspaces such that \((\cE,\cE_+,U)\) and \((\cE,\cE_+',U)\) are outgoing.
Then \((\cE,\cE_+,U)\) is equivalent to \((\cE,\cE_+',U)\).
\end{cor}

\begin{prf} In view of the Lax--Phillips Theorem (Theorem~\ref{thm:LP}),
  it suffices to verify that the translation actions on
  $L^2 (\R ,\cN)$ and $L^2 (\R ,\cN')$ are equivalent, if and only
  if the Hilbert spaces $\cN$ and $\cN'$ are isomorphic, i.e.,
  have the same Hilbert dimension.

  In the complex case, this follows from
  Theorem~\ref{thm:class2}  because the Hilbert dimension of $\cN$
  is the multiplicity
  of the purely Lebesgue spectral measure on $\R$, which is
  obtained by the Fourier transform.

  In the real case we complexify (see Section~\ref{sec:compl})
  and obtain $\cN_\C \cong \cN'_\C$, which
  implies that $\cN$ and $\cN'$ are isomorphic as real Hilbert spaces. 
\end{prf}

In the present paper, we shall mainly use the following versions of the Lax–Phillips Theorem obtained by Fourier transform. They provide a description
of the outgoing triples $(\cE,\cE_+,U)$ in terms of multiplication
operators. We refer to Appendix~\ref{sec:Hardy} for basic facts on the 
Hardy space $H^2(\C_+,\cN) = \cF L^2(\R_+,\cN) \subeq L^2(\R,\cN)$ (see Definition~\ref{def:Fourier} for the definition of the Fourier transform \(\cF\)).

\begin{cor}\label{cor:LaxPhillipsComplex}{\rm \textbf{(Spectral Lax--Phillips Theorem, Complex Version)}}
  Let $\cE$ be a complex Hilbert space. Then
  a closed subspace
  $\cE_+ \subeq \cE$ is outgoing for a unitary one-parameter group 
$(U_t)_{t \in \R}$ if and only if there exists a complex Hilbert space $\cN$ such that \((\cE,\cE_+,U)\) is equivalent to the triple \((L^2 (\R ,\cN),H^2(\C_+,\cN),S)\), where 
\begin{equation}\label{eq:stf}
  (S_tf)(x)= e^{itx} f(x) \qquad \mbox{ for } \quad t,x \in \R.
\end{equation}
This representation is unique up to a unitary isomorphism on~$\cN$.
\end{cor}

For the real case, we observe in Appendix~\ref{sec:Lp} that the Fourier transform of \(L^2 (\R ,\cN)\) for some real Hilbert space \(\cN\) is given by \(L^2 (\R ,\cN_\C)^\sharp\), the space of functions in \(L^2 (\R ,\cN_\C)\) invariant under the involution
\begin{equation}\label{eq:sharpDef}
f^\sharp(x) = J_\cN f(-x) \quad \mbox{ for } \quad x \in \R
\end{equation}
with \(J_\cN\) as in (\ref{def:JcN}).
The Fourier transform of \(L^2 (\R_+,\cN)\) is 
\begin{align*}
H^2(\C_+,\cN_\C)^\sharp = H^2(\C_+,\cN_\C) \cap L^2(\R,\cN_\C)^\sharp.
\end{align*}
We thus obtain the following corollary: 

  \begin{cor}{\rm \textbf{(Spectral Lax--Phillips Theorem, Real Version)} (\cite[Thm.~1.1.6]{Sch26})} \label{cor:LPReal}
\label{cor:LP-real}
Let $\cE$ be a real Hilbert space. Then a closed subspace
$\cE_+ \subeq \cE$
is outgoing for an orthogonal one-parameter group 
$(U_t)_{t \in \R}$ if and only if there exists a real Hilbert space $\cN$ such that 
\((\cE,\cE_+,U)\) is equivalent to the triple \((L^2 (\R ,\cN_\C)^\sharp,H^2(\C_+,\cN_\C)^\sharp,S^\sharp)\) with
$(S_t^\sharp f)(x) = e^{itx}f(x)$ for $t\in\mathbb{R}$
and $f^\sharp(x) = J_\cN f(-x)$. 
This representation is unique up to an orthogonal isomorphism of~$\cN$.
  \end{cor}

  \begin{rem} The uniqueness assertion in Corollary~\ref{cor:LaxPhillipsComplex} and Corollary~\ref{cor:LP-real} implies in
    particular that the automorphism groups 
    \[ \Aut(\cE,\cE_+,U) =\{ g \in \U(\cE) \colon
    g\cE_+ = \cE_+, (\forall  t \in \R)\ U_t g = g U_t \}
    \cong \U(\cN) \]
    in the complex case and
    \[ \Aut(\cE,\cE_+,U) =\{ g \in \OO(\cE) \colon
    g\cE_+ = \cE_+, (\forall t \in \R)\ U_t g = g U_t \}
    \cong \OO(\cN) \]
  in the real case only consist of multiplications with unitary/orthogonal operators on $\cN$.
  \end{rem}
  
\subsection{Complex and Real Versions of the Beurling--Lax Theorem}\label{sec:BL}
In this section, using the Lax--Phillips Theorem, we classify (semi-)outgoing subspaces of $L^2(\R,\cN)$ for the one-parameter group $(S_t)_{t \in \R}$ defined in (\ref{eq:stf}). It turns out that they are of the form \(M_F H^2(\C_+,\cN)\) with \(F \in L^\infty(\R,B(\cN))\) being a rigid function
(Definition~\ref{def:rigid}). We later generalize these results
from \(\R\) to smooth boundaries of simply connected domains.

We start with the definition of rigid functions:
\begin{definition}\label{def:rigid}(\cite[§ Operator functions]{Ha61})
Let \((X,\mu)\) be a measure space. We call a function \(F \in L^\infty(X,B(\cN),\mu)\) \textit{rigid}, if there exists a subspace \(\fU \subeq \cN\) such that, for almost every \(x \in X\), the operator \(F(x)\) is a partial isometry with initial subspace \(\fU\).
\end{definition}

To obtain rigid functions \(F \in L^\infty(\R,B(\cN))\), we frequently use the following proposition:

\begin{prop}\label{prop:SCommutant}{\rm (\cite[Prop.~B.3.1]{Sch26})}
Let \(\cN\) be a complex Hilbert space and consider the unitary one-parameter group \({(S_t)_{t \in \R} \subeq \U(L^2(\R,\cN))}\) defined by
\[(S_tf)(x) = e^{itx}f(x), \qquad x \in \R.\]
Then
\[(S_\R)' \coloneqq \{A \in B(L^2(\R,\cN)): (\forall t \in \R)\, AS_t = S_t A\} = \{M_F: F \in L^\infty(\R,B(\cN))\}.\]
\end{prop}

Given this proposition, we can now formulate our theorem classifying (semi-)outgoing subspaces of \(L^2(\R,\cN)\). This theorem generalizes the classical Beurling--Lax Theorem (\cite{La59}, Corollary \ref{cor:BeurlingComplex}) by replacing the assumption that the subspace is contained in the Hardy space with the weaker requirement that it is semi-outgoing. A detailed discussion of the relationship between the following theorem with the classical Beurling--Lax Theorem
is deferred to the latter part of this subsection.

\begin{thm}\label{thm:BeurGen}{\rm \textbf{(Complex Generalized Beurling--Lax Theorem)}}
Let \(\cN\) be a complex Hilbert space and let $\fM \subeq L^2(\R,\cN)$ be a closed subspace. Then \((L^2(\R,\cN),\fM,S)\) is semi-outgoing if and only if
there exists a rigid function $F \in L^\infty(\R,B(\cN))$ such that
\[ \fM = M_F H^2(\C_+,\cN).\]
The function \(F\) can be chosen to have unitary values
if and only if $(L^2 (\R ,\cN),\fM,S)$ is outgoing.
\end{thm}

\begin{prf} 
Assume that $(L^2 (\R ,\cN),\fM,S)$ is semi-outgoing and set
\[\cH \coloneqq \overline{\bigcup_{t \in \R} S_t \fM}.\]
Then \(\cH\) is \(S\)-invariant and, by construction, \((\cH,\fM,S)\) is outgoing. By the Lax--Phillips Theorem, there exists an isomorphism 
\[ \psi \colon (L^2(\R,\fU),H^2(\C_+,\fU),S) \to (\cH,\fM,S)\]
for some complex Hilbert space \(\fU\). Since \((\cH,S)\) is a subrepresentation of \((L^2(\R,\cN),S)\), we must have \(\dim \fU \leq \dim \cN\). Thus, without loss of generality, we can assume that \(\fU\) is a subspace of \(\cN\).
We set
\[\Psi \coloneqq \psi \oplus 0: L^2(\R,\fU) \oplus L^2(\R,\fU^\perp) \cong L^2(\R,\cN) \to \cH \oplus \cH^\perp \cong L^2(\R,\cN).\]
Then \(\Psi\) is a partial isometry with \(S_t \circ \Psi = \Psi \circ S_t\), \(t \in \R\), and therefore, by Proposition~\ref{prop:SCommutant} \(\Psi = M_F\) for some function $F \in L^\infty(\R,B(\cN))$. Since \(\Psi\) is a partial isometry with initial subspace \(L^2(\R,\fU)\), for almost every \(x \in \R\), the operator \(F(x)\) is a partial isometry with initial subspace \(\fU\), which shows that \(F\) is rigid. We then have
\[\fM = \psi(H^2(\C_+,\fU)) = \Psi(H^2(\C_+,\fU)) = M_F H^2(\C_+,\fU) = M_F H^2(\C_+,\cN)\]
because $M_F$ annihilates $L^2(\R, \fU^\bot)$.
The other implication
follows from Corollary \ref{cor:LaxPhillipsComplex} and the fact that \(M_F\) commutes with \((S_t)_{t \in \R}\) (Proposition~\ref{prop:SCommutant}).

For the last statement, we notice that the triple $(L^2 (\R ,\cN),\fM,S)$ is outgoing
if and only if \(\cH = L^2 (\R ,\cN)\), in which case, by Corollary~\ref{cor:IndependentFromSubspace}, we have \(\fU \cong \cN\). Choosing \(\fU = \cN\), we have \(M_F = \Psi = \psi\), so \(M_F\) is unitary and therefore \(F\) has unitary values almost everywhere. Conversely, if \(F\) has unitary values almost everywhere, the operator \(\psi \coloneqq M_F\) is an isomorphism between \((L^2(\R,\cN),H^2(\C_+,\cN),S)\) and \((L^2(\R,\cN),M_F H^2(\C_+,\cN),S)\).
\end{prf}

Using the exact same proof replacing each function space by its \(\sharp\)-invariant analog, we get the following real version of the theorem:
\begin{thm}\label{thm:BeurGenReal}{\rm \textbf{(Real Generalized Beurling--Lax Theorem)}}
  Let \(\cN\) be a real Hilbert space and let $\fM \subeq L^2 (\R ,\cN_\C)^\sharp$ be a closed subspace. Then the triple \((L^2 (\R ,\cN_\C)^\sharp,\fM,S^\sharp)\)
with $(S_t^\sharp f)(x) = e^{itx}f(x)$, $t \in \R$, is semi-outgoing if and only if
there exists a rigid function ${F \in L^\infty(\R,B(\cN_\C))^\sharp}$ such that
\[ \fM = M_F H^2(\C_+,\cN_\C)^\sharp.\]
Further, the function \(F\) can be chosen to have unitary values, if and only if $(L^2 (\R ,\cN_\C)^\sharp,\fM,S^\sharp)$ is outgoing.
\end{thm}
Next, we observe that, by the spectral versions of the Lax--Phillips Theorem (Corollaries \ref{cor:LaxPhillipsComplex} and \ref{cor:LP-real}), the triples \((L^2(\R,\cN),H^2(\C_+,\cN),S)\) and \((L^2(\R,\cN_\C)^\sharp,H^2(\C_+,\cN_\C)^\sharp,S^\sharp)\) are outgoing, so
\[\bigcap_{t \in \R} S_t H^2(\C_+,\cN) = \{0\} \qquad \text{and} \qquad \bigcap_{t \in \R} S_t^\sharp H^2(\C_+,\cN_\C)^\sharp = \{0\}.\]
Thus, for every subspace \(\fM \subeq H^2(\C_+,\cN)\) or \(\fM \subeq H^2(\C_+,\cN_\C)^\sharp\), respectively, we have 
\begin{equation}\label{eq:intersectionProp}
\bigcap_{t \in \R} S_t^{(\sharp)} \fM = \{0\}.
\end{equation}
We further observe that, given $F \in L^\infty(\R,B(\cN))$, by Lemma~\ref{lem:HardyInclusion}, we have 
\[\fM = M_F H^2(\C_+,\fU) \subeq H^2(\C_+,\cN),\]
if and only if \(F \in H^\infty(\C_+,B(\cN))\) (for the definition of the Hardy space \(H^\infty(\C_+,B(\cN))\) see Definition~\ref{def:HardyP}). The same equivalence holds in the real case, replacing every space by its \(\sharp\)-invariant analog. This motivates the following definition:
\begin{defn}(\cite[Chapt.~V.2]{SFBK10})
Elements of \(H^\infty(\C_+,B(\cN)) \cap L^\infty(\R,\U(\cN))\) or \(H^\infty(\C_+,B(\cN_\C))^\sharp \cap L^\infty(\R,\U(\cN_\C))\) respectively are called \textit{inner functions}.\begin{footnote}{See (\ref{eq:inftySharpDef}) for the definition of \(\sharp\) on \(L^\infty(\R,B(\cN_\C))\).} \end{footnote}
\end{defn}
The above discussion together with Theorems \ref{thm:BeurGen} and \ref{thm:BeurGenReal} yields the following results in the special case of \(\fM \subeq H^2(\C_+,\cN)\):
\begin{cor}{\rm \textbf{(Complex Spectral Beurling--Lax Theorem)} (\cite{La59})}\label{cor:BeurlingComplex}
Let \(\cN\) be a complex Hilbert space and let \(\fM \subeq H^2(\C_+,\cN)\) be a closed subspace. Then
\begin{equation*}
  S_t \fM \subeq \fM \quad \mbox{ for all } \quad t \geq 0
\end{equation*}
if and only if there exists a rigid function \(F \in H^\infty(\C_+,B(\cN))\) such that $\fM = M_F H^2(\C_+,\cN)$. Further, \(F\) can be chosen to be an inner function, if and only if \(\fM\) is outgoing.
\end{cor}
\begin{cor}\label{cor:BeurlingReal}{\rm \textbf{(Real Spectral Beurling--Lax Theorem)}} Let \(\cN\) be a real Hilbert space and let \(\fM \subeq H^2(\C_+,\cN_\C)^\sharp\) be a closed subspace. Then
\begin{equation*}
  S_t^\sharp \fM \subeq \fM \quad \mbox{ for all } \quad t \geq 0 
\end{equation*}
if and only if there exists a rigid function \(F \in H^\infty(\C_+,B(\cN_\C))^\sharp\) such that
\[\fM = M_F H^2(\C_+,\cN_\C)^\sharp.\]
Further, \(F\) can be chosen to be an inner function, if and only if \(\fM\) is outgoing.
\end{cor}
Our results can be summarized in the following table:
\begin{figure}[H]
\centering
\begin{tabular}{|c||c|c|}
\hline
 & \(\fM \subeq L^2\) & \(\fM \subeq H^2\) \\\hline\hline
\(\fM\) semi-outgoing & \(F \in L^\infty\) rigid & \(F \in H^\infty\) rigid \\\hline
\(\fM\) outgoing & \(F \in L^\infty\) unitary & \(F\) inner \\\hline
\end{tabular}
\end{figure}

We now want to generalize our results from the upper half plane \(\C_+\) with \(\R\) as its boundary to arbitrary simply connected domains \(\Omega\) with smooth boundary \(\partial \Omega\). We only focus on the complex case, because analogous results in the real case can be obtained by replacing spaces with their \(\sharp\)-fixed analog. We replace the Hilbert space \(L^2(\R,\cN)\) by \(L^2(\partial \Omega,\cN)\) and the Hardy space \(H^2(\C_+,\cN)\) by \(H^2(\Omega,\cN)\), defined as in Definition \ref{def:hardy-gen}. In order to find an appropriate replacement for the unitary one-parameter group \(S\), we notice that, by \cite[Lem.~B.6(b)]{ANS22}, the functions \((e_t)_{t \in \R_{\geq 0}}\), where \(e_t(x) := e^{itx}\), span a weakly dense subset in
\(H^\infty(\C_+)\). Therefore the invariance under \(S\) can be replaced by the condition
\begin{equation}
  \label{eq:MffM}
  M_f \fM \subeq \fM \quad \mbox{ for } \quad f \in H^\infty(\Omega).
\end{equation}
To replace the intersection property (\ref{eq:intersectionProp}), we use the following result:

\begin{lemma}\label{lem:semiout}
Let \(\Omega \subeq \C\) be a proper simply connected domain with smooth boundary \(\partial \Omega\). Further, let \(\cN\) be a complex Hilbert space and let \(\fM \subeq L^2(\partial \Omega,\cN)\) be a closed subspace. Then, setting
\[L^\infty(\partial \Omega,\C)^\times := \{f \in L^\infty(\partial \Omega,\C): (\exists g \in L^\infty(\partial\Omega,\C)): f \cdot g = \textbf{1}_{\partial \Omega}\},\]
for every subgroup \(G \subeq L^\infty(\partial \Omega,\T)\), whose span is weakly dense in \(L^\infty(\partial \Omega,\C)\), we have
\[\bigcap_{g \in G} M_g \fM = \bigcap_{f \in L^\infty(\partial \Omega,\C)^\times} M_f \fM.\]
\end{lemma}
\begin{proof}
The inclusion
\[\bigcap_{f \in L^\infty(\partial \Omega,\C)^\times} M_f \fM \subeq \fN
 \coloneqq \bigcap_{g \in G} M_g \fM \]
is trivial. \newpage

For the converse inclusion, we notice that, using that left-multiplications act transitively on \(G\), for every \(g \in G\), one has \(M_g \fN = \fN = M_g^* \fN\). Denoting by \(P_\fN \in B(L^2(\partial \Omega,\cN))\) the orthogonal projection onto \(\fN\), this yields \([M_g,P_\fN] = 0\). Since the functions in \(G\) span a weakly dense subset of \(L^\infty(\partial \Omega,\C)\), this implies \([M_f,P_\fN] = 0\) for every \(f \in L^\infty(\partial \Omega,\C)\). For \(f \in L^\infty(\partial \Omega,\C)^\times\), this entails \(M_f \fN = \fN\) and thus
\[\fN = M_f \fN = M_f \Big(\bigcap_{g \in G} M_g \fM\Big) \subeq M_f \left(M_{\textbf{1}_{\partial \Omega}} \fM\right) = M_f \fM. \qedhere\]
\end{proof}

We now observe that \(S_t = M_{e_t}\) for the functions \(e_t \in L^\infty(\R,\T)\), which span a weakly dense subset in
\(L^\infty(\R,\C)\) (see proof of \cite[Pro.~B.3.1]{Sch26}). Thus
\[\bigcap_{t \in \R} S_t \fM = \bigcap_{f \in L^\infty(\R,\C)^\times} M_f \fM.\]
This motivates the following definition:

\begin{definition}
  Let \(\Omega \subeq \C\) be a proper simply connected domain with smooth boundary. Further, let~\(\cN\) be a complex Hilbert space and
  let  \(\fM \subeq L^2(\partial \Omega,\cN)\) be a closed subspace. We say that \(\fM\) is semi-outgoing if
\[M_f \fM \subeq \fM \qquad \forall f \in H^\infty(\Omega) \qquad \text{and} \qquad \bigcap_{f \in L^\infty(\partial \Omega,\C)^\times} M_f \fM = \{0\}.\]
\end{definition}
\begin{remark}\label{rem:Ssemiout}
The above discussion shows that, for the case \(\Omega = \C_+\), this definition coincides with the definition of semi-outgoing in Definition \ref{def:outgoing}.
\end{remark}

With this generalization of semi-outgoingness, we can now formulate a version of the Beurling--Lax Theorem for simply connected domains:
\begin{thm}{\rm \textbf{(Beurling--Lax Theorem on Simply Connected Domains)}}\label{thm:HalmosGeneral}
Let \(\cN\) be a complex Hilbert space and let \(\Omega \subeq \C\) be a proper simply connected domain with smooth boundary. Then a closed subspace \(\fM \subeq L^2(\partial \Omega,\cN)\) is semi-outgoing if and only if there exists a rigid function \(F \in L^\infty(\partial \Omega,B(\cN))\) such that
\[\fM = M_F H^2(\Omega,\cN).\]
\end{thm}
\begin{proof}
In view of Remark~\ref{rem:GammaPsi},
it is sufficient to prove the theorem for the case \(\Omega = \C_+\). In this case, it follows by Lemma~\ref{lem:semiout}, Remark~\ref{rem:Ssemiout}, and Theorem~\ref{thm:BeurGen}.
\end{proof}
In the case \(\Omega = \D\), this theorem specializes to the following theorem of Halmos, in which
  {\it irreducible} means that the only subspace \(V \subeq \fM\) satisfying \(M_{\Id_\T}V = V\) is the trivial subspace \(V = \{0\}\).

\begin{theorem}\label{thm:Halmos}{\rm(\cite[Thm.~3]{Ha61})}
  Let \(\cN\) be a complex Hilbert space and let \(\fM \subeq L^2(\T,\cN)\) be a closed subspace. Then \(M_{\Id_\T} \fM \subeq \fM\), and \(\fM\) is
  irreducible for the operator \(M_{\Id_\T} \in B\left(L^2(\T,\cN)\right)\), if and only if there exists a rigid function \(F \in L^\infty(\T,B(\cN))\) such that
\[\fM = M_F H^2(\D,\cN).\]
\end{theorem}

\begin{proof}
By Theorem \ref{thm:HalmosGeneral}, it suffices to show that \(\fM\) is irreducible, if and only if \(\fM\) is semi-outgoing. Assume that \(\fM\) is semi-outgoing and let \(V \subeq \fM\) with \(M_{\Id_\T}V = V\). Then
\[V \subeq \bigcap_{n \in \Z} M_{\Id_\T^n} V \subeq \bigcap_{n \in \Z} M_{\Id_\T^n} \fM = \bigcap_{f \in L^\infty(\T,\C)^\times} M_{f} \fM = \{0\},\]
using Lemma~\ref{lem:semiout} in the penultimate step. Conversely, using again Lemma~\ref{lem:semiout}, the subspace
\[V \coloneqq \bigcap_{n \in \Z} M_{\Id_\T^n} \fM = \bigcap_{f \in L^\infty(\T,\C)^\times} M_{f} \fM \subeq \fM\]
satisfies \(M_{\Id_\T}V = V\), so if \(\fM\) is irreducible, it has to be trivial and thus \(\fM\) is semi-outgoing.
\end{proof}

\subsection{Connecting with Standard Subspaces}\label{sec:ConStand}

In this section we connect our results on triples of the form \((\cE,\cE_+,U)\) with \(U_t \cE_+ \subeq \cE_+\), \(t \geq 0\), to the theory of standard subspaces. We start with the following definition:

\begin{defn}
    Let \(\cH\) be a real Hilbert space and let
    $(U_t)_{t\in \R}$ be a strongly continuous
    orthogonal one-parameter group on \(\cH\). We write
\[\delta U \coloneqq \lim_{t\to 0}\frac{U_t-\1}{t}\]
for its densely defined skew-adjoint infinitesimal generator.
If, in addition, $\cH$ is complex and the operators $U_t$ are
unitary, then the operator $-i \delta U$ 
is self-adjoint by Stone's Theorem.
\end{defn}

\begin{rem}\label{rem:orthoUnitRel}
  If $(U_t)_{t \in \R}$ is a strongly continuous orthogonal one-parameter
  group on a real Hilbert space \(\cN\) with \(\ker(\delta U) = \{0\}\),
  then the closed operator $\delta U$ has a polar decomposition 
  \[\delta U = I \cdot |\delta U|,\]
  where $I$ is an orthogonal complex structure commuting with each~$U_t$.
  Thus $(U_t)_{t \in \R}$ can be viewed as a unitary one-parameter group
  on the complex Hilbert space $\cH_I$ (cf.~Section~\ref{sec:compl}), and
  \[ -I\delta U = |\delta U| > 0.\]
\end{rem}

These observations show that there is a one-to-one correspondence between strongly continuous unitary one-para\-me\-ter groups with strictly positive infinitesimal generator and strongly continuous orthogonal one-parameter groups whose infinitesimal generator has trivial kernel.

Next, given a strongly continuous orthogonal one-parameter group, we deduce formulas for the subspaces \(\cE_{-\infty}\) and \(\cE_{\infty}\) appearing in Definition \ref{def:outgoing}:

\begin{theorem}\label{thm:standOutConnection}
Let \(\cE\) be a real Hilbert space and \(\cE_+ \subeq \cE\) be a closed subspace. Further, let \(U\) be a strongly continuous orthogonal one-parameter group on \(\cE\) with
\[U_t \cE_+ \subeq \cE_+ \quad \mbox{ for } \quad t \geq 0
  \qquad \text{and} \qquad \ker \delta U = \{0\}.\]
Then the complex structure $I$ from
the polar decomposition \(\delta U = I |\delta U|\)
satisfies
\begin{equation}\label{eq:standOutCond}
\overline{\cE_+ + I\cE_+} = \cE_{-\infty}^\perp \qquad \text{and} \qquad \cE_+ \cap I \cE_+ = \cE_{\infty}.
\end{equation}
\end{theorem}

\begin{prf}
  Let \(\cH \coloneqq \overline{\cE_+ + I\cE_+}\). 
Since the polar factor $I$ of the normal operator $\delta U$
    is contained in the real von Neumann algebra generated by $(U_t)_{t \in \R}$, we have 
\begin{equation}\label{eq:HEInftyIncl}
\cH = \overline{\cE_+ + I\cE_+} \subeq \overline{\bigcup_{t \in \R}U_t \cE_+} = \cE_{-\infty}^\perp.
\end{equation}
In order to prove the converse inclusion, we notice that \(\sigma(-i\delta U) \subeq [0,\infty)\) and that, for every \(\lambda \in [0,\infty)\), the function \(\C_+ \cup \R \ni z \mapsto e^{iz\lambda}\) is bounded by \(1\). Thus, by Borel functional calculus in the complex Hilbert space \(\cE_I\), we get a function
\[\C_+ \cup \R \ni z \mapsto e^{z\delta U} \in B(\cE_I),\]
that is strongly continuous, holomorphic on \(\C_+\), and bounded by \(1\). Hence, for $v,w\in\cE$, the function
\[f_{w,v}:\C_+ \cup \mathbb{R}\to\mathbb{C}, \quad z \mapsto \langle w|e^{z\delta U} v\rangle_{\cE_I}\]
is contained in $H^\infty(\C_+)$. Note that 
\[f_{w,v}(t) = \langle w| e^{ t\delta U}v\rangle_{\cE_I} = \langle w| U_t v\rangle_{\cE_I}\quad \mbox{ for } \quad t \in \R.\]
For $t\geq0$, we have $U_t\cE_+ \subeq \cE_+$ and \([U_t,I] = 0\), so, for every $v\in\cH = \overline{\cE_+ + I\cE_+}$, and thus
$U_tv \in \cH$. This implies that, for $v\in\cH$ and $w\in\cH^{\perp}$,
we have 
\[f_{w,v}(t) = \langle w| U_t v\rangle_{\cE_I} = 0 \quad
  \mbox{ for } \quad t \geq 0.\]
By Proposition \ref{thm:boundvalScalar}, this implies $f_{w,v}\equiv 0$. In particular, we get \[0=f_{w,v}(t) = \langle w| U_t v\rangle_{\cE_I} \qquad \forall t \in \R, v \in \cH, w \in \cH^\perp.\]
Thus $U_tv\in\cH^{\perp\perp}=\cH$ for all \(v \in \cH\) and \(t \in \R\). Therefore, $U_t\cH\subseteq\cH$ for all $t\in\mathbb{R}$. This shows that
\[\cE_{-\infty}^\perp = \overline{\bigcup_{t \in \R}U_t \cE_+}
  \subeq  \cH\]
and thus, together with (\ref{eq:HEInftyIncl}), we get $\cE_{-\infty}^\perp = \cH$. We similarly obtain 
\[\overline{\bigcup_{t \in \R}U_t \cE_+^\perp} = \overline{\cE_+^\perp + I\cE_+^\perp}.\]
Taking orthogonal complements, this yields
\[\cE_\infty = \bigcap_{t \in \R}U_t \cE_+ = \overline{\bigcup_{t \in \R}U_t \cE_+^\perp}^\perp = \overline{\cE_+^\perp + I\cE_+^\perp}^\perp = \cE_+ \cap I \cE_+. \qedhere\]
\end{prf}
The expressions in (\ref{eq:standOutCond}) are precisely the ones found in the definition of a \textit{standard subspace}:

\begin{defn} \label{def:stand} 
Let $\cH$ be a complex Hilbert space. 
A closed real subspace $\sV \subeq \cH$ is called 
{\it standard} if  
\begin{equation*}
  \sV \cap i \sV = \{0\} 
\quad \mbox{ and } \quad \oline{\sV + i \sV} = \cH.
\end{equation*} 
To the standard subspace $\sV$, we associate a {\it pair of modular 
  objects} $(\Delta_\sV, J_\sV)$ as follows.
The operator 
\[ \sigma_\sV \colon \sV + i \sV \to \cH, \quad 
x + i y \mapsto x- iy \] 
is closed, hence has a polar decomposition 
$\sigma_\sV = J_\sV \Delta_\sV^{1/2}$, where
the {\it modular operator}
$\Delta_\sV = \sigma_\sV^* \sigma_\sV$ is positive self-adjoint and $J_\sV$ is a {\it conjugation} (an antiunitary 
involution). These two operators satisfy the modular relation 
$J_\sV \Delta_\sV J_\sV = \Delta_\sV^{-1}$.
We refer to \cite{Lo08} for the basic theory of standard subspaces.

Given, in addition, a strongly continuous unitary one-parameter group \((U_t)_{t \in \R}\) on $\mathcal{H}$, we say that $(\sV,U)$ is a \textit{positive standard pair} if $U_t\sV\subseteq \sV$ for every $t\geq0$ and $-i\delta U\geq 0$. We say that a positive standard pair is \textit{non-degenerate} if \(-i\delta U > 0\),
i.e., if \(\ker \delta U = \{0\}\).
\end{defn}

Using  this definition, we can formulate the following corollary to Theorem~\ref{thm:standOutConnection}:
\begin{cor}\label{cor:outStandPair}
Let \(\cE\) be a real Hilbert space and \(\cE_+ \subeq \cE\) be a closed subspace. Further, let \(U\) be a strongly continuous orthogonal one-parameter group on \(\cE\) with
\[U_t \cE_+ \subeq \cE_+ \quad \mbox{ for } t \geq 0.\]
Then the following are equivalent:
\begin{enumerate}[\rm (a)]
\item \((\cE,\cE_+,U)\) is a real outgoing triple.
\item \((\cE_+,U)\) is a non-degenerate positive standard pair in the complex Hilbert space \(\cE_I\) with \(I\) obtained by polar decomposition \(\delta U = I \cdot |\delta U|\).
\end{enumerate}
\end{cor}
\begin{proof}
By Theorem~\ref{thm:standOutConnection}, we only have to show that \(\ker \delta U = \{0\}\) if (a) holds. So let \(f \in \ker \delta U\). Then \(U_t f = f\) for all \(t \in \R\). Further, since \((\cE,\cE_+,U)\) is outgoing, we have \(\cE = \overline{\bigcup_{t \in \R} U_t \cE_+}\), so there exist sequences \((t_n)_{n \in \N}\) in \(\R\) and \((f_n)_{n \in \N}\) in \(\cE_+\) with
\[U_{t_n}f_n \xrightarrow{n \to \infty} f.\]
Then
\[\left\lVert f_n - f\right\rVert = \left\lVert U_{t_n}f_n - U_{t_n}f\right\rVert = \left\lVert U_{t_n}f_n - f\right\rVert \xrightarrow{n \to \infty} 0,\]
so, since \(\cE_+\) is closed, we have \(f = \lim_{n \to \infty} f_n \in \cE_+\). Using that \(U_t f = f\) for all \(t \in \R\), this yields
\[f \in \bigcap_{t \in \R} U_t \cE_+ = \{0\},\]
which shows that \(\ker \delta U = \{0\}\).
\end{proof}

\begin{ex}\label{ex:standEx}
By the Lax--Phillips Theorem (Corollary \ref{cor:LPReal}), every real outgoing triple is isomorphic to a triple of the form \((L^2(\R,\cN_\C)^\sharp,H^2(\C_+,\cN_\C)^\sharp,S^\sharp)\) for some real Hilbert space~\(\cN\). Given the polar decomposition
\[\delta S^\sharp = M_{i \cdot \Id_\R} = M_{i \cdot \sgn} \cdot M_{|\cdot|},\]
by Corollary~\ref{cor:outStandPair}, setting \(I \coloneqq M_{i \cdot \sgn}\), the Hardy space \(H^2(\C_+,\cN_\C)^\sharp\) is a standard subspace in the complex Hilbert space \(L^2(\R,\cN_\C)^\sharp_I\) and \((H^2(\C_+,\cN_\C)^\sharp,S^\sharp_I)\) is a non-degenerate positive standard pair. One can verify that the corresponding modular operators are given by
\begin{equation}\label{eq:standardModOp}
(J_\sV f)(x) = i \sgn(x) f(-x) \qquad \text{and} \qquad \big(\Delta_\sV^{- \frac{is}{2\pi}}f\big)(x) = e^{\frac s2} f(e^s x)
\end{equation}
(see \cite[Prop.~C.2.4]{Sch26}).
\end{ex}

We now describe how several classical theorems on standard subspaces relate to the results established above.
One  well-known result on standard subspaces is Borchers' Theorem:
\begin{theorem}{\rm \textbf{(Borchers' Theorem on Standard Subspaces)} (\cite[Thm.~II.9]{Bo92}, \cite[Thm.~2.2.1]{Lo08})} Let $(\sV,U)$ be a positive standard pair. Then, for every \(t,s\in\mathbb{R}\), 
\begin{equation}\label{eq:Borchers}
\Delta_\sV^{is}U_t\Delta_\sV^{-is}=U_{e^{-2\pi s}t} \qquad \text{and} \qquad J_\sV U_tJ_\sV =U_{-t}.
\end{equation}
\end{theorem}
Using the above results, we can provide a short alternative proof
of this theorem in the non-degenerate case:
\begin{proof}
  Let $(\sV,U)$ be a non-degenerate positive standard pair on a complex Hilbert space \(\cH\). Then, by Remark \ref{rem:orthoUnitRel}, $(U_t)_{t \in \R}$ is a strongly continuous orthogonal one-parameter group on the real Hilbert space \(\cH^\R\) with \(\ker \delta U = \{0\}\) and polar decomposition \(\delta U = (i\1) |\delta U|\). Since, by assumption, $(\sV,U)$ is a non-degenerate positive standard pair on \(\cH = \cH^\R_{(i\1)}\), we can apply Corollary~\ref{cor:outStandPair} to see that \((\cH^\R,\sV,U)\) is a real outgoing triple.

By the real Lax--Phillips Theorem (Corollary \ref{cor:LPReal}), we then have
\[(\cH^\R,\sV,U) \cong (L^2(\R, \cN_\C)^\sharp,
  H^2(\C_+,\cN_\C)^\sharp,S^\sharp)\]
for some real Hilbert space \(\cN\). This implies that \(\cH \cong L^2(\R, \cN_\C)^\sharp_I\) for some complex structure \(I \in B(L^2(\R, \cN_\C)^\sharp)\). Since \(-i\delta U > 0\), we also have $-I\delta S^\sharp > 0$, which, by Example~\ref{ex:standEx} implies \(I = M_{i \cdot \sgn}\). We thus have
\[(\cH,\sV,U) \cong (L^2(\R, \cN_\C)^\sharp_I, H^2(\C_+,\cN_\C)^\sharp,S^\sharp_I)\]
and therefore, without loss of generality, we may assume that the modular operators are given by (\ref{eq:standardModOp}), which are easily verified to satisfy the relations in Borchers' Theorem.
\end{proof}

Conversely, we can use Borchers' Theorem to prove the real Lax--Phillips Theorem. For this, we observe that the relations (\ref{eq:Borchers}) allow
  to construct an antiunitary representation of the affine group of
  the real line. Using the representation theory of this group, we can prove the following theorem:

\begin{theorem}{\rm (cf. \cite[Prop.~C.2.4]{Sch26})} \label{thm:C24}
  Let $(\sV,U)$ be a non-degenerate positive standard pair on a complex Hilbert space \(\cH\). Then, there exists a real
Hilbert space $\cN$ and a unitary operator $\psi:\cH\to L^2(\mathbb{R},\mathcal{N}_{\mathbb{C}})^\sharp_I$ with \(I
\coloneqq M_{i\cdot\sgn}\), such that
  \[ \psi(\sV)=H^2(\mathbb{C}_+,\mathcal{N}_{\mathbb{C}})^{\sharp}
    \quad \mbox{ and } \quad \psi\circ U_t=S_t^\sharp \circ \psi
\quad  \mbox{ for } \quad t\in\mathbb{R}.\]
\end{theorem}

The real Lax--Phillips Theorem (Corollary \ref{cor:LPReal}) can then be proved as follows:
\begin{proof}
  Let \((\cE,\cE_+,U)\) be a real outgoing triple. Then,
  by Corollary~\ref{cor:outStandPair}, the polar decomposition \(\delta U = I \cdot |\delta U|\) provides a complex structure $I$, for which \((\cE_+,U)\) is a non-degenerate positive standard pair in the complex Hilbert space \(\cE_I\). By Theorem \ref{thm:C24}, we then have
\[(\cE_I,\cE_+,U) \cong \left(L^2(\mathbb{R},\mathcal{N}_{\mathbb{C}})^\sharp_I,H^2(\mathbb{C}_+,\mathcal{N}_{\mathbb{C}})^{\sharp},S^\sharp\right)\]
and therefore the corresponding result
  for the underlying real spaces follows.
\end{proof}
In the context of standard subspaces, the following proposition by Longo and Witten characterizes invariant subspaces compatible with the structure of a positive standard pair:
\begin{prop}\label{prop:Longo}{\rm (\cite[Prop. 2.7]{LW11})}
Let \(\cH\) be a complex Hilbert space and let \((\sV,U)\) be a non-degenerate positive standard pair. Then a standard subspace \(\sW \subeq \sV\) satisfies
\[U_t \sW \subeq \sW \qquad \mbox{ for } \quad t \geq 0,\]
if and only if \(\sW = g\sV\) for some \(g \in E(\sV,U)\), where
\[E(\sV,U) := \{g \in \U(\cH): g\sV \subeq \sV, (\forall t \in \R) \,g U_t=U_t g\}.\]
\end{prop}
\nin By Theorem \ref{thm:C24}, setting \(I \coloneqq M_{i\cdot\sgn}\), this statement is equivalent to the following:

\textit{Let \(\cN\) be a real Hilbert space. Then a standard subspace \(\sW \subeq H^2(\C_+,\cN_\C)^\sharp\) satisfies
\[S_t^\sharp \sW \subeq \sW \qquad \mbox{ for } \quad t \geq 0,\]
if and only if \(\sW = g H^2(\C_+,\cN_\C)^\sharp\) for some \(g \in E(H^2(\C_+,\cN_\C)^\sharp,S^\sharp_I)\).}

\nin Next we observe that:
\begin{enumerate}
\item By Example \ref{ex:standEx}, we have \(- I\delta S^\sharp > 0\) in the complex Hilbert space \(L^2(\mathbb{R},\mathcal{N}_{\mathbb{C}})^\sharp_I\). Then, by Corollary \ref{cor:outStandPair}, the condition of \(\sW\) being a standard subspace with \(S_t^\sharp \sW \subeq \sW\) for all \(t \geq 0\) is equivalent to \((L^2(\mathbb{R},\mathcal{N}_{\mathbb{C}})^\sharp,\sW,S^\sharp)\) being outgoing.
\item The condition \(g \in E(H^2(\C_+,\cN_\C)^\sharp,S^\sharp_I)\) is equivalent to
\[g(S_t^\sharp)_I = (S_t^\sharp)_I g \quad \mbox{ for } \quad t \in \R, \qquad gH^2(\C_+,\cN_\C)^\sharp\subeq H^2(\C_+,\cN_\C)^\sharp \qquad \text{and} \qquad g^{-1}=g^*.\]
By Proposition~\ref{prop:SCommutant}, the first condition is equivalent to \(g = M_G\) for some operator-valued function \(G \in L^\infty(\R,B(\cN_\C))^\sharp\), and the second then is equivalent to \(G \in H^\infty(\C_+,B(\cN_\C))^\sharp\) by Lemma~\ref{lem:HardyInclusion}\begin{footnote}
  {Proposition~\ref{prop:SCommutant} and Lemma~\ref{lem:HardyInclusion} are formulated for the non-\(\sharp\)-invariant case, however, using the fact that
    \({L^2(\R,\cN_\C) = \C L^2(\R,\cN_\C)^\sharp}\) and \(H^2(\C_+,\cN_\C) = \C H^2(\C_+,\cN_\C)^\sharp\), we readily verify the corresponding \(\sharp\)-invariant versions.}\end{footnote}. The third identity then is equivalent to \(G\) being an inner function. This implies
\begin{equation*}
E(\sV,S) = \{M_G: G \in H^\infty(\C_+,B(\cN_\C))^\sharp \text{ is an inner function}\}.
\end{equation*}
\end{enumerate}
The above statement is thus equivalent to:

\textit{Let \(\cN\) be a real Hilbert space and let \(\sW \subeq H^2(\C_+,\cN_\C)^\sharp\) be a closed subspace. Then the triple \((L^2(\mathbb{R},\mathcal{N}_{\mathbb{C}})^\sharp,\sW,S^\sharp)\) is outgoing, if and only if \(\sW = M_G H^2(\C_+,\cN_\C)^\sharp\) for some inner function \(G \in H^\infty(\C_+,B(\cN_\C))^\sharp\).}

\nin This shows that the Longo--Witten result (Proposition \ref{prop:Longo}) is ``equivalent'' to the real Beurling--Lax Theorem (second statement in Corollary \ref{cor:BeurlingReal}). 

\section{Complex Structures}\label{sec:ComplStr}

In the previous section, we have seen that non-degenerate positive standard pairs \((\sV,U)\) on a complex Hilbert space \(\cH\) produce real outgoing triples \((\cH^\R,\sV,U)\). By the real Lax--Phillips Theorem (Corollary \ref{cor:LPReal}), we have 
\begin{equation}\label{eq:StandardLP}
(\cH^\R,\sV,U) \cong (L^2(\R, \cN_\C)^\sharp, H^2(\C_+,\cN_\C)^\sharp,S^\sharp)
\end{equation}
for some real Hilbert space \(\cN\) with $f^\sharp(x) = J_\cN f(-x)$ as in (\ref{eq:sharpDef}) 
and $(S_t f)(x) = e^{itx} f(x)$ as in (\ref{eq:stf}).
Since the isomorphism in the Lax--Phillips Theorem is only real linear, it is not clear which complex structure \(I\) on \(L^2(\R, \cN_\C)^\sharp\) satisfies \(\cH \cong L^2(\R, \cN_\C)^\sharp_I\). However, exploiting that \(-i\delta U > 0\), by unitary equivalence,
we also have
\[0 < -I \cdot \delta S^\sharp \qquad \Rightarrow \qquad \delta S^\sharp = I \cdot |\delta S^\sharp|,\]
which, together with \(\ker \delta S^\sharp = \{0\}\), uniquely determines
\(I := \delta S^\sharp |\delta S^\sharp|^{-1}\) via polar decomposition.

If, on the other hand, we drop the positivity assumption on the infinitesimal generator of~\(U\), the complex structure is no longer uniquely determined. The situation that we consider is the following:  Given a complex Hilbert space \(\cH\) and a closed real subspace \(\sV \subeq \cH\), we consider unitary one-parameter groups \((U_t)_{t \in \R}\) on \(\cH\) for which \((\cH^\R,\sV,U)\) is
real outgoing. Such unitary one-parameter groups occur for example in the following situations:
\begin{enumerate}[\rm (1)]
\item The monotone geodesics in the reflection space
    $\Stand(\cH)$ of standard subspaces on \(\cH\), see \cite{Ne18,Sch26}.
\item Suppose that \(\cH\) carries a non-degenerate positive energy representation \(U(a,\Lambda)\) of the orthochronous Poincar\'e group \(\R^{1+d}\rtimes \OO^+_{1,d}(\R)\), i.e. suppose that the infinitesimal generator of positive time-like translations is strictly positive. Further, consider the two light-like translations in \(x_1\)-direction \(U_\pm(t):= U((\pm t,t\be_1),\1)\), \(t \in \R\) and assume that \(\sV\) is a standard subspace invariant under the semigroups \(\left(U_\pm(t)\right)_{t > 0}\) (for example the standard subspace associated to the right Rindler wedge in an algebraic quantum field theory). Then \(\sV\) is also invariant under the space-like translations in \(x_1\)-direction, using the fact that
\begin{equation}\label{eq:spaceLightRel}
U((0,2t\be_1),\1) = U((\pm t,t\be_1),\1)U((\mp t,t\be_1),\1) = U_\pm(t)U_\mp(t), \qquad t \in \R.
\end{equation}
Now let \(P_\pm\) be the orthogonal projection onto \(\ker(\delta U_\pm)\). First, we observe that
\begin{equation*}
U((2t,0),\1) = U((t,t\be_1),\1)U((t,-t\be_1),\1) = U_+(t)U_-(-t), \qquad t \in \R.
\end{equation*}
which implies that
\begin{equation}\label{eq:kerInterTriv}
P_+ \cH \cap P_- \cH \subeq \ker(H) = \{0\},
\end{equation}
denoting by \(H\) the infinitesimal generator of the time translations \(\left(U((t,0),\1)\right)_{t \in \R}\), which has trivial kernel due to the assumption that the representation \(U\) is non-degenerate.

Further, by the mean ergodic theorem, in the strong operator topology, one has
\[P_\pm = \lim_{T \to \infty} \frac 1T \int_0^T U_\pm(t) \,dt,\]
which, using that \(\sV\) is closed and invariant under \(\left(U_\pm(t)\right)_{t>0}\), implies \(P_\pm \sV \subeq \sV\) and thus
\[\sV = P_\pm \sV \oplus (\1-P_\pm) \sV.\]
Then \({((1-P_\pm)\sV,(1-P_\pm) U_\pm)}\) is a non-degenerate positive/negative standard pair on \((1-P_\pm) \cH\), so, by Corollary~\ref{cor:outStandPair}\footnote{Corollary~\ref{cor:outStandPair} can also be applied to non-degenerate negative standard pairs after multiplying the complex structure by \(-1\).}, the triple \({((1-P_\pm)\cH^\R,(1-P_\pm)\sV,(1-P_\pm) U_\pm)}\) is a real outgoing triple, so
\[\bigcap_{t > 0} (\1-P_\pm)  U_\pm(t) \sV = 0 \qquad \text{and} \qquad \overline{\bigcup_{t < 0} (\1-P_\pm)  U_\pm(t) \sV} = (\1-P_\pm) \cH.\]
Then, by (\ref{eq:spaceLightRel}), we have
\begin{align*}
  \bigcap_{t \in \R} U((0,2t\be_1),\1)\sV &= \bigcap_{t > 0} U((0,2t\be_1),\1) \sV
                                            \ {\buildrel\eqref{eq:spaceLightRel}\over =}\ \bigcap_{t > 0} U_\pm(t)U_\mp(t) \sV \subeq \bigcap_{t > 0} U_\pm(t) \sV
\\& = P_\pm \left(\bigcap_{t > 0} U_\pm(t) \sV\right) \oplus \left(\bigcap_{t > 0} (\1-P_\pm)  U_\pm(t) \sV\right) \subeq P_\pm \cH.
\end{align*}
This yields
\[\bigcap_{t \in \R} U((0,2t\be_1),\1)\sV \subeq P_+ \cH \cap P_- \cH = \{0\},\]
using (\ref{eq:kerInterTriv}) in the last step. Similarly, we see that
\begin{align*}
\overline{\bigcup_{t \in \R} U((0,2t\be_1),\1)\sV} &= \overline{\bigcup_{t < 0} U((0,2t\be_1),\1) \sV}
                                            \ {\buildrel\eqref{eq:spaceLightRel}\over =}\ \overline{\bigcup_{t < 0} U_\pm(t)U_\mp(t) \sV} \supeq \overline{\bigcup_{t < 0} U_\pm(t) \sV}
\\& = P_\pm \left(\overline{\bigcup_{t < 0} U_\pm(t) \sV}\right) \oplus \left(\overline{\bigcup_{t < 0} (\1-P_\pm)  U_\pm(t) \sV}\right) \supeq (1-P_\pm) \cH.
\end{align*}
This yields
\[\overline{\bigcup_{t \in \R} U((0,2t\be_1),\1)\sV} \supeq \overline{(1-P_+) \cH + (1-P_-) \cH} = \left(P_+\cH \cap P_-\cH\right)^\perp = \{0\}^\perp = \cH,\]
showing that \((\cH^\R,\sV,U((0,2t\be_1),\1)_{t \in \R})\) is outgoing. However, the unitary one-parameter group \(U((0,2t\be_1),\1)_{t \in \R}\) does not have a positive or negative generator.
\end{enumerate}
In both of these cases, (\ref{eq:StandardLP}) still holds by the Lax--Phillips Theorem. However, it is no longer clear how to recover the complex structure on \(L^2(\R, \cN_\C)^\sharp\). For this reason, in Section \ref{sec:3.1}, we investigate those orthogonal
complex structures $I$ on $L^2(\R, \cN_\C)^\sharp$  for
which $(S^\sharp_t)_{t \in \R}$ becomes a unitary one-parameter group on the complex Hilbert space $L^2(\R,\cN_\C)^\sharp_I$, i.e., those orthogonal complex structures commuting with $S^\sharp$. In Section~\ref{sec:compStrStand}, we then discuss those complex structures
for which, in addition, the real subspace
\[ H^2(\C_+,\cN_\C)^\sharp \subeq L^2(\R,\cN_\C)^\sharp_I\]
is standard.

\subsection{Complex Structures on Real Subrepresentations}\label{sec:compStr}
\label{sec:3.1}

To avoid heavy notation, in this subsection,
  we consider a complex Hilbert space $\cK$ with a conjugation
  $J$, instead of the complexification $\cN_\C$ of a real Hilbert
  space $\cN$, endowed with the canonical conjugation $J_\cN$.
We assume that $\cK$ is separable.\begin{footnote}
{{The key arguments in this section would also work in the non-separable 
case, but they would be more complicated. In particular 
the theory of spectral multiplicity would involve uncountable cardinals 
(cf.\ \cite{Ha57}), and} $\cK$-valued $L^2$ and $L^\infty$-spaces 
would have to be treated in a less intuitive way.}\end{footnote}  
By setting \(\cK := \cN_\C\) and \(J = J_\cN\), these two pictures are equivalent.
We fix \(\cK\) and \(J\) for the rest of this section.
On $\cH \coloneqq L^2(\R,\cK)$, we consider the unitary one-parameter group defined by 
\begin{equation}
  \label{eq:ux}
 (S_t f)(x) = e^{itx} f(x) \quad \mbox{ for } \quad t,x \in \R, 
\end{equation}
and the conjugation
\begin{equation}
  \label{eq:fsharp}
  f^\sharp(x) := J	 f(-x), 
\end{equation}
commuting with~$S$, so that  
we obtain an orthogonal one-parameter group $(S^\sharp)_{t \in \R}$ 
on the real subspace $\cE := L^2(\R,\cK)^\sharp$.
\begin{rem} An element $F \in H^2(\C_+,\cK)$ satisfies 
$F^\sharp = F$ if and only if $F(-\oline z) = J F(z)$ for all $z \in \C_+$, 
which, by the identity theorem, is equivalent to $F(i\R_+) \subeq \cK^J$. 
\end{rem} 

The following lemma shows that, using $\sharp$ as a conjugation on $\cH$ 
commuting with $S$,  constitutes no restriction of generality.  

\begin{lem} \label{lem:3.1} 
  Any conjugation $\flat$ on $\cH = L^2(\R,\cK)$,
  commuting with $S$ is conjugate to $\sharp$ under a unitary operator commuting with $S$ . 
\end{lem}

\begin{prf} The pair $(S,\sharp)$ defines an antiunitary representation 
of the graded group $\R \times \{\pm 1\}$ on $\cH$, 
and so does any pair $(S,\flat)$ for any conjugation \(\flat\) commuting with $S$. 
Then \cite[Thm.~2.11(a)]{NO17} implies the existence of 
$T \in \U(\cH) \cap S(\R)'$ with $T \flat T^{-1} = \sharp$.
\end{prf}

We want to classify the orthogonal complex structures $I$ on $\cE$, commuting  with $S^\sharp$,
  hence turning it into a unitary one-parameter group
  on the complex Hilbert space $\cE_I$. They are characterized by the following lemma:

\begin{lem}\label{lem:compMult}
  \label{lem:3.2} The orthogonal complex structures $I$ on the real Hilbert space
  $\cE = L^2(\R,\cK)^\sharp$, commuting 
  with $S^\sharp$, are precisely those for which the unitary one-parameter group $S^\sharp \oplus S^\sharp$ on the complex Hilbert space $\cE_I \oplus \cE_{-I}$ is of pure multiplicity $\dim \cK$.
\end{lem}

\begin{proof} For an orthogonal complex structure $I$ on $\cE$, the unitary one-parameter group $S^\sharp \oplus S^\sharp$ on the complex Hilbert space $\cE_I \oplus \cE_{-I}$ is of pure multiplicity $\dim \cK$ if and only if there exists a unitary $S$-intertwiner from \(\cE_I \oplus \cE_{-I}\) onto \(L^2(\R,\cK) = \cH\). So let us first assume that $I$ is an orthogonal complex structure on $\cE$ commuting with $S^\sharp$ and let us show that such an intertwiner exists.
  The complex structure $I$ extends to a unitary complex structure \(I_\C\) on the complexification $\cH  \cong (\cH^\sharp)_\C$, which is complex linear and commutes with $\sharp$. Thus~$\cH$ decomposes into $\pm i$-eigenspaces $\cH =  \cH_+ \oplus \cH_-$. We then consider the map 
\begin{equation}
  \label{eq:phi1}
\Phi \: \cE_I \oplus \cE_{-I} \to \cH, \quad 
\Phi(\xi,\eta) := 
\frac{1}{\sqrt 2}(\xi - i I \xi) + \frac{1}{\sqrt 2}(\eta + i I \eta) 
\in \cH_+ + \cH_-.\end{equation}
The complex linearity of $\Phi$ follows from
\begin{equation*}
\Phi(I\xi,-I\eta) = i \Phi(\xi,\eta)\quad \mbox{ for }  \quad \xi,\eta \in \cE.
\end{equation*}
Further, since \(S^\sharp\) commutes with both \(i\) and \(I\),
\(\Phi\) is an $S$-intertwiner. Lastly, the orthogonality of $I$ implies that, for \(\xi \in \cE\), we have
\begin{align*}
\left\lVert \frac{1}{\sqrt 2}(\xi  \mp i I \xi)\right\rVert^2_\cH &= \frac 12 \left[\braket*{\xi}{\xi}_\cH + \braket*{I\xi}{I\xi}_\cH\right] \mp \frac i2 \left[\braket*{\xi}{I\xi}_\cH - \braket*{I\xi}{\xi}_\cH\right]
\\&= \braket*{\xi}{\xi}_\cH - i \braket*{\xi}{\pm I\xi}_\cH = \left\lVert \xi \right\rVert^2_{\cE_{\pm I}}.
\end{align*}
This shows that \(\Phi\) is also isometric since \(\cH_+\) and \(\cH_-\) are orthogonal. Moreover \(\Phi\) is invertible and therefore unitary, hence the desired unitary \(S\)-intertwiner.

If, conversely, a unitary $S$-intertwiner 
$\Phi \:  \cE_I \oplus \cE_{-I} \to \cH$ exists, then, for every \(\xi \in \cE\) and \(t \in \R\), we get
\begin{align*}
\Phi\left(S^\sharp_t I\xi,S^\sharp_t(-I)\xi\right) &= S_t\Phi\left(I\xi,-I\xi\right) = S_t i\Phi(\xi,\xi)
\\&= i S_t \Phi(\xi,\xi) = i\Phi\left(S^\sharp_t \xi,S^\sharp_t \xi\right) = \Phi\left(I S^\sharp_t \xi,(-I) S^\sharp_t \xi\right)
\end{align*}
and thus \(S^\sharp_t I\xi = I S^\sharp_t \xi\), showing that \(I\) commutes with \(S^\sharp\).
\end{proof}

We now characterize the complex structures 
$I$ on $\cE$ appearing in Lemma \ref{lem:compMult}. If \(I\) commutes with \(S^\sharp\), then \((\cE_I,S^\sharp_I)\) defines a unitary one-parameter group. Applying Theorem~\ref{thm:class2} to the spectral measure of its infinitesimal generator, we see that the one-parameter group \((\cE_I,S^\sharp)\) is unitarily equivalent to the one given by $(S_t f)(x) = e^{itx} f(x)$ on the complex Hilbert space
\begin{equation}\label{eq:EIDecomp}
 \Bigg(\hat\bigoplus_{n \in \N} L^2(\R, \mu_n; \C^n)\Bigg)
 \oplus  L^2(\R, \mu_\infty; \ell^2),
\end{equation} 
where $(\mu_n)_{n \in \N \cup \{\infty\}}$ are mutually singular Borel measures on $\R$. Since
\begin{equation}\label{eq:SSharpI}
-I\delta S^\sharp = -iI M_{\Id_\R},
\end{equation}
and \(\sigma(iI) \subeq \{\pm 1\}\), for every measurable subset \(E \subeq \R\), we have
\[P_{-I \delta S^\sharp}(E) \subeq L^2(E,\cK) \oplus L^2(-E,\cK).\]
In particular, the spectral measure \(P_{-I \delta S^\sharp}\) is absolutely continuous. This shows that all measures $(\mu_n)_{n \in \N \cup \{\infty\}}$ in (\ref{eq:EIDecomp}) are absolutely continuous with respect to 
Lebesgue measure. After a suitable unitary transformation,
multiplying every function by the square root of the corresponding Radon-Nikodym derivative, the measure classes can be represented by mutually disjoint measurable subsets $(X_n)_{n \in \N\cup \{\infty\}}$ of $\R$, such that, as representation,
we have 
\begin{equation}\label{eq:MultRep}
\cE_I \cong 
\bigoplus_{n \in \N \cup \{\infty\}} L^2(X_n, \cK_n) \quad \mbox{ with } \quad 
\dim \cK_n = n.
\end{equation}
Putting $X_0 := \R \setminus \bigcup_{n \in \N \cup \{\infty\}} X_n$, we thus obtain a measurable partition 
\begin{equation} \label{eq:r-part}
  \R = X_0 \dot\cup X_1 \dot\cup \cdots \dot\cup X_\infty
\end{equation}
By Theorem~\ref{thm:class2}, the sets $(X_n)_{n \in \{0\} \cup \N\cup \{\infty\}}$ are uniquely determined up to sets of Lebesgue measure zero. In these terms, the spectral type of the complex structure $I$ is completely 
encoded in the measurable partition \eqref{eq:r-part}. 
The following lemma characterizes the partitions that occur: 

\begin{lem} \label{lem:3.3} Let \(I\) be a complex structure on the Hilbert space \(\cE = L^2(\R,\cK)^\sharp\) commuting with \((S^\sharp_t)_{t \in \R}\) and let
$\R = X_0 \dot\cup X_1 \dot\cup \cdots \dot\cup X_\infty$ be a measurable partition such that \((\cE_I,S^\sharp)\) is unitarily equivalent to the multiplication representation of $\R$ on 
\begin{equation*}
\bigoplus_{n \in \N \cup \{\infty\}} L^2(X_n, \cK_n) \quad \mbox{ with } \quad 
\dim \cK_n = n.
\end{equation*}
Then the following conditions hold modulo Lebesgue zero-sets:
\begin{itemize}
\item[\rm(a)] If $\dim \cK = N < \infty$, then $X_n = \eset$ for $n > N$ 
and $X_j = - X_{N-j}$ for $j = 0,\ldots, N$. 
\item[\rm(b)] If $\dim \cK = \infty$, then $X_\infty \cup  -X_\infty = \R$.
\end{itemize}
\end{lem}

\begin{prf} 
  By \eqref{eq:MultRep} we have
\[(\cE,-I) \cong \bigoplus_{n \in \N \cup \{\infty\}} L^2(-X_n, \cK_n),\]
so that 
\begin{equation}
  \label{eq:edouble}
\cE_I\oplus \cE_{-I}  \cong 
\bigoplus_{n \in \N \cup \{\infty\}} L^2(X_n, \cK_n) 
\oplus \bigoplus_{n \in \N \cup \{\infty\}} L^2(-X_n, \cK_n).
\end{equation}
Then, by Lemma \ref{lem:compMult}, we have to characterize those partitions for which the right-hand 
side is of pure multiplicity $\dim \cK$ with full support $\R$.

\nin (a) $\dim \cK = N < \infty$:  
As we identify sets modulo zero sets, 
$X_n = \eset$ for $n > N$ because $L^2(\R,\cK)$ contains no subrepresentation 
of multiplicity $n > N$. We thus have a finite partition 
$\R = X_0 \dot\cup \cdots \dot\cup X_N$, and on 
$X_j \cap -X_k$ the multiplicity in \eqref{eq:edouble} is  $j + k$. 
Hence, up to sets of measure~$0$, we have 
$k = N-j$ whenever $X_j \cap -X_k \not=\eset$ 
and thus $X_j = - X_{N-j}$ for every $j= 0,\ldots, N$. 
If, conversely, $X_j = - X_{N-j}$ for every $j= 0,\ldots, N$, then 
\eqref{eq:edouble} is of pure multiplicity~$N$, i.e., isomorphic to 
$L^2(\R,\cK)$. 

\nin (b) $\dim \cK =  \infty$:  
For $n,m \in\N_0$, the multiplicity on $X_n \cap - X_m$ 
is finite, so that these are zero sets and we may assume that 
$X_n \cap - X_m = \eset$. This implies that 
$X_n \subeq - X_\infty$ for $n \in \N_0$, which is equivalent to 
$X_\infty^c \subeq -X_\infty$, and this means that $X_\infty \cup - X_\infty = \R$. 
If, conversely, $X_\infty \cup - X_\infty = \R$, then 
\eqref{eq:edouble} is of pure multiplicity~$\infty$, i.e., isomorphic to 
$L^2(\R,\cK)$.
\end{prf}
We now describe the complex structures appearing in Lemma \ref{lem:compMult} more concretely. For this, we make the following observations:

\begin{rem}\label{rem:complStrucObser}
\begin{enumerate}[\rm (a)]
\item On $\cH = L^2(\R,\cK)$, by Proposition~\ref{prop:SCommutant}, the
  commutant of $(S_t)_{t \in \R}$ from \eqref{eq:ux} is the von Neumann algebra
$\cM := L^\infty(\R,B(\cK))$. On this algebra,
\[A^\sharp(x) := J A(-x) J \quad \mbox{ for } \quad A \in \cM, x \in \R,\]
defines an antilinear involutive automorphism satisfying
\[ A^\sharp f := (A f^\sharp)^\sharp  \quad \mbox{ for } \quad f \in \cH, A \in \cM.\] 
In view of \(\cE = \cH^\sharp\), we then have 
\[ \cM^\sharp := \{ A \in \cM \colon A^\sharp = A \} 
= \{ A \in \cM \colon A \cE \subeq \cE \}. \] 
We therefore have to understand orthogonal complex structures $I$ in
the real von Neumann algebra $\cM^\sharp$.
\item To any unitary complex structure  \(I\),
  on a complex Hilbert space $\cH$, we associate a projection by 
\[p \coloneqq \frac{\1 - i I}{2}.\]
Then
\[ \ker(I - i \1) = p\cH \quad \mbox{ and } \quad 
\ker(I + i \1) = (\1-p)\cH.\]
Conversely,  for any projection \(p\) on a complex Hilbert space,
\(I \coloneqq i (2p - \1)\) is a unitary complex structure.
\item In our concrete case \(I \in \cM\), since \(\cM\) is a complex
  algebra, also \(p \in \cM\). As 
\[ I^\sharp = -i(2p^\sharp - \1) = i( 2(\1 - p^\sharp) - \1),\] 
the condition \(I \in \cM^\sharp\), i.e., $I^\sharp = I$ is equivalent to $p^\sharp = \1 - p$. Therefore  \(p\cH \perp p^\sharp\cH\), so that the map 
\begin{equation}\label{eq:pHEI}
p\cH \to \cE_I,  \quad \xi \mapsto \frac{1}{\sqrt 2}(\xi + \xi^\sharp)
\end{equation}
is isometric. Further, this map is complex linear because, for \(\xi \in p\cH\), we have
\[I \xi = i(2p-\1)p\xi = i\xi \qquad \text{and} \qquad I \xi^\sharp = I^\sharp \xi^\sharp = (I\xi)^\sharp = (i\xi)^\sharp\]
and thus
\begin{align*}
\frac{1}{\sqrt 2}((i\xi) + (i\xi)^\sharp) = I \left[\frac{1}{\sqrt 2}(\xi + \xi^\sharp)\right].
\end{align*}
Finally, we observe that, for \(f \in \cE = \cH^\sharp\), we have
\[(\1-p)f = p^\sharp f^\sharp = (pf)^\sharp,\]
so, setting \(\xi \coloneqq \sqrt{2} pf \in p\cH\), we have
\[f = pf + (\1-p)f = pf + (pf)^\sharp = \frac{1}{\sqrt 2}(\xi + \xi^\sharp),\]
implying that the map (\ref{eq:pHEI}) is surjective and thus it is a unitary isomorphism.
\end{enumerate}
\end{rem}

These observations allow us to construct concrete
complex structures on \(\cE\) in terms of projections on \(\cH\)
satisfying \(p^\sharp = \1-p\).

\begin{ex} \label{ex:concreteCompStruc}
\begin{enumerate}[\rm (a)]
\item In the finite dimensional case $\dim \cK = N < \infty$, we  construct examples of projections \(p\) on \(\cH\) such that
\[p\cH = \bigoplus_{n=0}^N L^2(X_n,\cK_n),\quad \mbox{ where } \quad 
  \R = X_0 \dot\cup X_1 \dot\cup \cdots \dot\cup X_N\]
is a partition satisfying condition (a) in Lemma \ref{lem:3.3} and, for \(n = 0,\dots,N\), \(\cK_n \subeq \cK\) is an \(n\)-dimensional subspace.
This means  that 
\[p = \sum_{n = 0}^N \1_{X_n} \cdot p_{\cK_n},\]
where \(p_{\cK_n}\) is the orthogonal projection onto the subspace \(\cK_n \subeq \cK\). The condition \({p^\sharp = \1 - p}\) is then equivalent to
\begin{align*}
  \bigoplus_{n = 0}^N L^2(X_n,\cK_n^\perp) &= (\1-p)\cH
                                             = p^\sharp \cH = \bigoplus_{n = 0}^N L^2(-X_n,J\cK_n)
\\&= \bigoplus_{n = 0}^N L^2(X_{N-n},J\cK_n) = \bigoplus_{n = 0}^N L^2(X_n,J\cK_{N-n})
\end{align*}
using condition (a) in Lemma \ref{lem:3.3} in the penultimate step. This is equivalent to
\[\cK_{N-n} = J\cK_n^\perp \quad \mbox{ for }  \quad n = 0,\dots,N.\]
We thus obtain examples of projections \(p\) with \(p^\sharp = \1-p\) as follows: For \({0 \leq n < \frac N2}\), we can choose without any restriction subspaces \(\cK_n \subeq \cK\) and define \({\cK_{N-n} \coloneqq J\cK_n^\perp}\). If $N$ is odd, this already defines a projection with the desired properties, and if $N$ is even, it remains to find a subspace
\(\cK_{N/2}\) satisfying \(\cK_{N/2} = J \cK_{N/2}^\bot\). To this end, consider the complex bilinear form 
\[ \beta(\xi,\eta) := \la J \xi| \eta \ra \]
on~$\cK$. Then it means that $\cK_{N/2}$ is a
Lagrangian subspace of $(\cK,\beta)$. Such Lagrangian subspaces can, for example, be constructed from an orthonormal basis \((b_1,\dots,b_N)\) of the real space \(\cK^J\) via
\[\cK_{N/2} \coloneqq \spann_\C\{b_j + ib_{N/2+j}: j = 1,\dots,N/2\}.\]
It is easy to see that then
\[J\cK_{N/2} \coloneqq \spann_\C\{b_j - ib_{N/2+j}: j = 1,\dots,N/2\} = \cK_{N/2}^\perp.\]
Choosing our subspaces as above, the isomorphism \(\cE_I \oplus \cE_{-I} \cong L^2(\R,\cK)\) becomes explicit: By Remark \ref{rem:complStrucObser},
using $\frac{\1+iI}{2} = \1-p,$ 
we have
\[\cE_I \cong p\cH = \bigoplus_{n \in \N \cup \{0,\infty\}} L^2(X_n,\cK_n) \qquad \text{and} \qquad \cE_{-I} \cong (\1-p)\cH = \bigoplus_{n \in \N \cup \{0,\infty\}} L^2(X_n,\cK_n^\perp),\]
so that $\cE_I \oplus \cE_{-I} = L^2(\R,\cK).$
\item If $\dim \cK = \infty$, then
  condition (b)  
in Lemma~\ref{lem:3.3} leads to a partition 
\begin{equation*}
 \R = X_0 \cup X_1 \cup \cdots \cup X_n \cup 
\cdots \cup (X_\infty \cap - X_\infty) 
\cup \cdots \cup - X_n \cup \cdots \cup - X_1 \cup - X_0
\end{equation*}
because the subsets $(-X_n)_{n \in \N_0}$ are all contained in $X_\infty$ 
and their union complements the intersection $X_\infty \cap - X_\infty$.

We construct examples of projections \(p\) on \(\cH\) such that
\[p\cH = \Big(\bigoplus_{n \in \N_0} L^2(X_n,\cK_n)\Big) \oplus
  \Big(\bigoplus_{n \in \N_0} L^2(-X_n,\cK^n_\infty)\Big) \oplus L^2(X_\infty \cap -X_\infty,\cK_\infty),\]
where \(\cK_n \subeq \cK\) is a \(n\)-dimensional subspace and \(\cK^n_\infty \subeq \cK\) are infinite dimensional subspaces. This means that
\[p = \left(\sum_{n = 0}^\infty \1_{X_n} \cdot p_{\cK_n} \right) + \left(\sum_{n = 0}^\infty \1_{-X_n} \cdot p_{\cK^n_\infty} \right) + \1_{X_\infty \cap - X_\infty} \cdot p_{\cK_\infty}.\]
Then 
\[\qquad  p^\sharp \cH
  = \Big(\bigoplus_{n \in \N_0} L^2(-X_n,J\cK_n)\Big) \oplus \Big(\bigoplus_{n \in \N_0} L^2(X_n,J\cK^n_\infty)\Big) \oplus L^2(X_\infty \cap -X_\infty,J\cK_\infty),\]
and
\[ (\1 -p)\cH
  =\Big(\bigoplus_{n \in \N_0} L^2(X_n,\cK_n^\perp)\Big)
  \oplus \Big(\bigoplus_{n \in \N_0} L^2(-X_n,\big(\cK^n_\infty\big)^\perp)\Big) \oplus
  L^2(X_\infty \cap -X_\infty,\cK_\infty^\perp).\]
Therefore
$p^\sharp = \1 -p$ is equivalent to
\[\cK_\infty = J\cK_\infty^\perp \qquad \text{and}
  \qquad (\forall n \in \N_0)\ \cK^n_\infty = J\cK_n^\perp.\]
We thus obtain examples of projections \(p\) satisfying
\(p^\sharp = \1-p\) as follows: For \({n \in \N_0}\), we choose
arbitrary $n$-dimensional subspaces \(\cK_n \subeq \cK\)
and define \(\cK^n_\infty \coloneqq J\cK_n^\perp\). We also choose $\cK_\infty \subeq \cK$ in such a way that 
$J \cK_\infty = \cK_\infty^\bot$. That this is always possible can be argued as in the finite-dimensional case (cf.\ \cite[Lemma~I.1]{Ne02}).

Choosing our subspaces described as above, the isomorphisms \(\cE_I \oplus \cE_{-I} \cong L^2(\R,\cK)\) becomes explicit: We have
\[\cE_I \cong p\cH = \Big(\bigoplus_{n \in \N_0} L^2(X_n,\cK_n)\Big) \oplus \Big(\bigoplus_{n \in \N_0} L^2(-X_n,\cK^n_\infty)\Big) \oplus L^2(X_\infty \cap -X_\infty,\cK_\infty)\]
and
{\footnotesize\[\cE_{-I} \cong (\1-p)\cH = \Big(\bigoplus_{n \in \N_0} L^2(X_n,\cK_n^\perp)\Big) \oplus \Big(\bigoplus_{n \in \N_0}
    L^2\big(-X_n,(\cK^n_\infty)^\perp\big)\Big) \oplus L^2(X_\infty \cap -X_\infty,\cK_\infty^\perp),\]}
which immediately yields \(\cE_I \oplus \cE_{-I} \cong L^2(\R,\cK)\).
\end{enumerate}
\end{ex}
\begin{rem} \label{rem:3.9} 
\begin{enumerate}[\rm (a)]
\item For $N < \infty$, the subspaces $\cK_j$, $j \leq N$, 
  from Example~\ref{ex:concreteCompStruc} are determined by those for
  $j \leq N/2$ via the relation 
$\cK_{N-j} = J \cK_j^\bot$. Let 
\[ \deg(\cK_j) 
:= \dim \Big(\cK_j \cap (J\cK_j)^\bot\Big) = \dim(\cK_j \cap \cK_{N-j}) 
\] 
be the dimension of the radical of the complex bilinear form 
$\beta(\xi,\eta) := \la J\xi | \eta \ra$ on $\cK_j$. 
Then $\deg(\cK_j) \in \{0,\ldots, j\}$ and, for $j < N/2$, all values occur 
for suitably chosen subspaces $\cK_j$. 
For $j = N/2$, we have $J\cK_{N/2} = \cK_{N/2}^\bot$, so that 
$\deg(\cK_{N/2}) = N/2$ and $\cK_{N/2}$ is maximal isotropic in the complex 
quadratic space $(\cK,\beta)$. 

\item For $N = \infty$ a similar statement applies to the subspaces 
$\cK_j$ of dimension $j$, and $\cK_\infty$ is also maximal isotropic 
in $(\cK,\beta)$.  

\item If some  $\cK_j$, for which \(X_j\) has positive Lebesgue measure, is chosen in such a way that 
$\deg(\cK_j)= 0$, then $\cK_j \cap \cK_{N-j} = \{0\}$, 
so that the condition in Theorem~\ref{thm:standclassif} below is always satisfied
in this case.
\end{enumerate}
\end{rem}

In Lemma~\ref{lem:3.3}, we have seen necessary conditions on a partition of \(\R\) for it to appear in the multiplication representation (\ref{eq:MultRep}). In Example~\ref{ex:concreteCompStruc} we have seen that each partition satisfying these conditions can in fact be realized. We thus get the following result:
\begin{prop} \label{prop:3.6}
  Let \(I\) be a complex structure on the Hilbert space \(\cE\) commuting
  with the one-parameter group \((S^\sharp_t)_{t \in \R}\) and let
  $\R = X_0 \dot\cup X_1 \dot\cup \cdots \dot\cup X_\infty$ be a measurable partition such that the $\R$-representation \((\cE_I,S^\sharp_I)\) is unitarily equivalent to the multiplication representation of $\R$ on 
\begin{equation*}
\bigoplus_{n \in \N \cup \{\infty\}} L^2(X_n, \cK_n) \quad \mbox{ with } \quad 
\dim \cK_n = n.
\end{equation*}
Then, the partitions occurring in this context are precisely the partitions that satisfy
\begin{itemize}
\item[\rm(a)] If $\dim \cK = N < \infty$, then $X_n = \eset$ for $n > N$ 
and $X_j = - X_{N-j}$ for $j = 0,\ldots, N$. 
\item[\rm(b)] If $\dim \cK = \infty$, then $X_\infty \cup  -X_\infty = \R$.
\end{itemize}
\end{prop}

With this, we finally get the following classification theorem of complex structures: 

\begin{thm}{\rm(Normal Form Theorem for complex structures)} 
\label{thm:classif}
Let $I$ be a complex structure on $\cE = L^2(\R,\cK)^\sharp$. Then \(I\) commutes with the unitary one-parameter group $(S^\sharp_t f)(x) = e^{itx} f(x)$, if and only if 
\[I = g^{-1}i(2p-\1)g\]
for some function \(g \in \U(\cM)^\sharp = L^\infty(\R,\U(\cK))^\sharp\) and some projection \(p \in L^\infty(\R,B(\cK))\) with \(p^\sharp = 1-p\), that is of the following form:
\begin{itemize}
\item[\rm(a)] If $\dim \cK = N < \infty$, there exists a measurable partition \(\R = X_0 \dot\cup X_1 \dot\cup \cdots \dot\cup X_N\) and \mbox{$j$-dimensional} 
subspaces $\cK_j \subeq \cK$, \(j=0,\dots,N\), with
\[X_j = -X_{N-j},\quad  \cK_j^\bot = J\cK_{N-j} \quad \mbox{ for } \quad j = 0,\ldots, N,\] 
such that
\begin{equation}\label{eq:formPFin}
 p = \sum_{j = 0}^N \1_{X_j} p_{\cK_j},
 \end{equation}
 where $p_{\cK_j}$ is the projection onto $\cK_j \subeq \cK$. 
\item[\rm(b)] If $\dim \cK = \infty$, there exists a measurable partition \(\R = X_0 \dot\cup X_1 \dot\cup \cdots \dot\cup X_\infty\) and $j$-dim\-en\-sio\-nal 
subspaces $\cK_j \subeq \cK$, \(j \in \N_0 \cup \{\infty\}\), such that
\[ \R = X_0 \cup X_1 \cup \cdots \cup X_n \cup 
\cdots \cup (X_\infty \cap - X_\infty) 
\cup \cdots \cup - X_n \cup \cdots \cup - X_1 \cup - X_0\]
defines a partition of \(\R\) up to sets of zero Lebesgue measure
 and 
\begin{equation}\label{eq:formPInfin}
p = \sum_{j = 0}^\infty \1_{X_j} p_{\cK_j} 
+ \1_{X_\infty \cap - X_\infty} \cdot p_{\cK_\infty} 
+ \sum_{j = 0}^\infty \1_{-X_j} \cdot p_{\cK_\infty^j},
\end{equation} 
where $\cK^j_\infty := J \cK_j^\bot$, $j \in \N_0$, 
and $\cK_\infty \subeq \cK$ is infinite-dimensional with 
$J \cK_\infty = \cK_\infty^\bot$. 
  \end{itemize}
\end{thm}

\begin{prf} 
  Let \(I\) be any orthogonal complex structure on \(\cE\)
  commuting with the one-parameter group
  \(S^\sharp\) and let \(N \coloneqq \dim \cK \in \N \cup \{\infty\}\).
  Then, as unitary $\R$-representations,   we  have 
\[\cE_I \cong \bigoplus_{n = 0}^{\dim \cK} L^2(X_n,\cK_n),\]
where \(\cK_n\) is an \(n\)-dimensional complex Hilbert space and \(\R = X_0 \dot\cup X_1 \dot\cup \cdots \dot\cup X_N\) is a partition satisfying
condition (a) or (b) in Lemma~\ref{lem:3.3}. By Example~\ref{ex:concreteCompStruc}, there  exists a projection \(p\) of the form (\ref{eq:formPFin}) or (\ref{eq:formPInfin}), such that, for \(\tilde I \coloneqq i(2p-\1)\), we have
\[\cE_{\tilde I} \cong \bigoplus_{n = 0}^{\dim \cK} L^2(X_n,\cK_n) \cong \cE_I\]
as unitary $\R$-representations, which implies that there exists $g \in \U(\cM)^\sharp$ such that \(\tilde Ig = gI\) or, equivalently, \(I = g^{-1} \tilde I g\). Conversely, every such complex structure commutes with \(S^\sharp\) by construction.
\end{prf}

\begin{rem}   The group $\U(\cM)^\sharp$ consists of measurable maps
\[ g \colon \R \to \U(\cK) \quad \mbox{  satisfying } \quad 
g(x) = g(x)^\sharp= J g(-x) J \] 
for almost all $x \in \R$. For a projection 
$p = \sum_{j=0}^N \1_{X_j} p_{\cK_j}$, we then have
  \[ (g^{-1} pg)(x) = \sum_j  \1_{X_j}(x) p_{g(x)^{-1}\cK_j},\] 
  so that it leads to parameter-dependent subspaces $g(x)^{-1}\cK_j$.
If 
$g$ is constant on $X_j$, the subspaces $g(x) \cK_j$ are independent of $x \in X_j$. This is also true if all operators $g(x)$ commute
  with $P_{\cK_j}$.
\end{rem}

\subsection{Complex Structures for which the Hardy Space is Standard}
\label{sec:compStrStand}

In this section, we characterize those complex structures $I$ in the
normal form of Theorem~\ref{thm:classif}, for which
the Hardy space $H^2(\C_+,\cK)^\sharp$ is a standard subspace in 
the complex Hilbert space $L^2(\R,\cK)^\sharp_I$. We start by presenting a unified framework for the complex structures appearing in this context:

\nin {\bf Convention:} 
To treat both cases $\dim \cK < \infty$ and $\dim \cK = \infty$ in the
Normal Form Theorem~\ref{thm:classif} simultaneously, throughout this subsection, we consider projections $p$ of the 
form 
\begin{equation}
  \label{eq:p-normform}
 p = \sum_{\ell \in L} \1_{Y_\ell} p_{\cK_\ell} 
\quad \mbox{ with } \quad J \cK_\ell = \cK_{\ell'}^\bot
\end{equation}
for a measurable partition 
$\R = \bigcup_{\ell \in L} Y_\ell$ by subsets $Y_\ell$ of positive measure, for which
there exists an involution
$L \to L, \ell \mapsto \ell'$ with $Y_{\ell'} = -Y_\ell$. This presentation is obtained as follows:
\begin{itemize}
\item In the case \(N \coloneqq \dim \cK < \infty\), one defines \(L\) to be the set of all \(j \in \{0,\dots,N\}\) for which \(X_j\) has positive Lebesgue measure and defines \(Y_\ell \coloneqq X_\ell\) and \(\ell' \coloneqq N-\ell\).
\item In the case \(\dim \cK = \infty\), one defines \(\tilde L\) to be the set of all \(j \in \N_0\) for which \(X_j\) has positive Lebesgue measure and sets \(L_\infty := \{\infty\}\) if \(X_\infty \cap -X_\infty\) has positive Lebesgue measure and \(L_\infty := \eset\) if \(X_\infty \cap -X_\infty\) has zero Lebesgue measure. One then defines
\[L \coloneqq (\tilde L \times \{-1,1\}) \cup L_\infty\]
and sets
\[Y_\ell \coloneqq \begin{cases} \epsilon X_j & \text{if } \ell = (j,\epsilon) \in \tilde L \times \{-1,1\} \\ X_\infty \cap -X_\infty & \text{if } \ell = \infty\end{cases}\]
and
\[\ell' \coloneqq \begin{cases} (j,-\epsilon) & \text{if } \ell = (j,\epsilon) \in \tilde L \times \{-1,1\} \\ \infty & \text{if } \ell = \infty.\end{cases}\]
\end{itemize}
Thus, in this presentation 
we omit those summands in Theorem~\ref{thm:classif} for which $X_j$ is a set 
of measure zero. \newpage

In this paper, we do not give a full classification of all functions \(g \in L^\infty(\R,\U(\cK))^\sharp\) and projections \(p\) as in (\ref{eq:p-normform}), for which \(H^2(\C_+,\cK)^\sharp\) is standard in $L^2(\R,\cK)^\sharp_I$ where \({I = g^{-1}i(2p-\1)g}\). However, we do so under the assumption that \([g,p] = 0\), i.e. that \({I = i(2p-\1)}\):

\begin{thm} \label{thm:standclassif}
Let \(p\) as in {\rm(\ref{eq:p-normform})} and set $I = i(2p-\1)$. Then $\sV \coloneqq H^2(\C_+,\cK)^\sharp$ is standard in the complex Hilbert space $L^2(\R,\cK)^\sharp_I$, if and only if 
\begin{equation}\label{eq:intCond}
\bigcap_{\ell \in L} \cK_\ell = \{0\}.
\end{equation}
\end{thm}

\begin{prf}
Set $\ff :=  \bigcap_{\ell \in L} \cK_\ell$. We first assume that $H^2(\C_+,\cK)^\sharp$ is standard $L^2(\R,\cK)^\sharp_I$. We want to show that \(\ff = \{0\}\). Choosing \(\ell \in L\), we get
\[ J \ff \subeq J \cK_\ell = \cK_{\ell'}^\bot \subeq \ff^\bot.\] 
Therefore 
$\tilde \ff := \ff + J \ff$ is a closed $J$-invariant
subspace of $\cK$. We now consider the subspace 
\[\sW := H^2(\C_+,\tilde \ff)^\sharp \subeq H^2(\C_+,\cK)^\sharp = \sV.\] 
Elements $F \in \sW$ are of the form $F = F_1 + F_2$ 
with $F_1 \in H^2(\C_+,\ff)$, $F_2 \in H^2(\C_+,J\ff)$ and $F_1^\sharp = F_2$ (this last equality follows from \(F^\sharp = F\)). Then, since
\(\ff \subeq \cK_\ell\), for every \(\ell \in L\), we have \(pF_1 = F_1\). This yields
\[IF_1 = IpF_1 = i(2p-\1)pF_1 = ipF_1 = iF_1\]
and thus
\[IF_2 = I(F_1^\sharp) = (IF_1)^\sharp = (iF_1)^\sharp.\]
In particular, we get
\[ I F = I(F_1 + F_2) = (i F_1) + (iF_1)^\sharp \in \sW.\] 
This shows that $I\sW = \sW$. We thus have
\[H^2(\C_+,\tilde \ff)^\sharp = \sW = \sW \cap I\sW \subeq \sV \cap I \sV = \{0\},\]
implying \(\tilde \ff = \{0\}\) and therefore \(\ff = \{0\}\).

Now we assume, conversely, that $\ff = \{0\}$ and 
show that $\sV$ is standard in the Hilbert space $L^2(\R,\cK)^\sharp_I$. So, let \(F \in \sV \cap I\sV\). For $\ell \in L$ and
$x \in Y_\ell$, we then have 
\[ (I F)(x) = i(2p(x)-\1)F(x)
= i(2 p_{\cK_\ell} -\1) F(x).\]
Using that
\[I F \in I(I\sV) = \sV \subeq H^2(\C_+,\cK) \qquad \text{and} \qquad i(2 p_{\cK_\ell} -\1) F \in i(2 p_{\cK_\ell} -\1) \sV \subeq H^2(\C_+,\cK),\]
by Theorem~\ref{thm:HardyVector}(b), this yields
\begin{equation}\label{eq:Irela}
I F = i(2 p_{\cK_\ell} -\1) F
\end{equation}
or, equivalently, 
\[p_{\cK_\ell} F = \frac{\1-iI}{2} F \qquad \mbox{ for } \quad\ell \in L.\]
As the right-hand side is independent of $\ell$, 
the same holds for $p_{\cK_\ell} F$. 
We conclude that, for any $\ell \in L$, we have 
$p_{\cK_\ell} F(\R) \subeq  \bigcap_{\ell \in L} \cK_\ell = \{0\}$, i.e., \(p_{\cK_\ell} F = 0\). In view of \eqref{eq:Irela}, this leads to $I F = -i F$. We then get
\[-iF = IF = (IF)^\sharp = (-iF)^\sharp = iF\]
and thus \(F=0\). This shows that \(\sV \cap I\sV = \{0\}\).

It remains to show that $\sV + I \sV$ is dense in $L^2(\R,\cK)^\sharp$. Its real orthogonal space
in $L^2(\R,\cK)^\sharp$ is 
\[ \sV^\bot \cap I \sV^\bot 
= H^2(\C_-, \cK)^\sharp \cap I H^2(\C_-, \cK)^\sharp, \] 
which is trivial by a similar argument as above. This proves 
that $\sV$ is a standard subspace. 
\end{prf}

\begin{thm} {\rm(Spectral type of outgoing one-parameter groups 
on standard subspaces)} \label{thm:spectypeclassif} 
Consider the spectral types specified in {\rm Proposition~\ref{prop:3.6}}: 
\begin{itemize}
\item[\rm(a)] If $\dim \cK = N < \infty$, then $X_n = \eset$ for $n > N$ 
and $X_j = - X_{N-j}$ for $j = 0,\ldots, N$. 
\item[\rm(b)] If $\dim \cK = \infty$, then $X_\infty \cup  -X_\infty = \R$.
\end{itemize}
These are precisely those occurring for 
unitary one-parameter groups \(U\) on a complex Hilbert space \(\cH\) and standard subspaces $\sV \subeq \cH$ such that 
$(\cH^\R,\sV,U)$ is outgoing. 
\end{thm}

\begin{prf} As the triples 
$(L^2(\R,\cK)^\sharp, H^2(\C_+,\cK)^\sharp,S^\sharp)$ with 
$(S_t^\sharp f)(x) = e^{itx} f(x)$ are outgoing, we only have to 
argue that every spectral type specified 
in Proposition~\ref{prop:3.6} occurs for a complex structure 
$I$ for which $H^2(\C_+, \cK)^\sharp$ is standard. 

In view of Theorem~\ref{thm:standclassif}, it suffices to show 
that a projection~$p$ as in \eqref{eq:p-normform} 
can always be chosen in such a way that 
$\bigcap_{\ell \in L} \cK_\ell = \{0\}$. 
In view of Remark~\ref{rem:3.9}, this can always be 
achieved if there exists an $\ell$ with $\ell' \not=\ell$ 
because we may then choose $\cK_{\ell'} = J \cK_\ell^\bot$ 
in such a way that $\cK_{\ell'} \cap \cK_\ell = \{0\}$,
i.e., $\beta$ is non-degenerate  on $\cK_\ell$.

It remains to consider the situation where 
$\ell' = \ell$ for all $\ell \in L$. 
Then $L = \{\ell\}$ is a one-element set, $X_\ell = \R$,
and $p = \1_\R p_{\cK_\ell}$.
Clearly, condition (\ref{eq:intCond}) in Theorem~\ref{thm:standclassif} does not hold for this projection,
  but we are free to choose other projections for which it does.
  
If $N = \dim \cK < \infty$, we have \(\ell = \ell' = N - \ell\), so \(N = 2\ell\). 
In this case, we choose a $J$-invariant subspace 
$\cK_\ell \subeq \cK$ of dimension $\ell = N/2$.
If $N = \infty$, we choose a $J$-invariant subspace 
$\cK_\ell \subeq \cK$ of infinite dimension and codimension.
In both cases, since both \(\cK_\ell\) and \(\cK_\ell^\perp\) are \(J\)-invariant subspaces, the projection 
\begin{equation*}
  q := \1_{\R_+} p_{\cK_\ell} + \1_{\R_-} p_{\cK_\ell^\bot}
\end{equation*}
is also of the form \eqref{eq:p-normform} and satisfies
\[ q^\sharp 
= \1_{\R_-} p_{J\cK_\ell} + \1_{\R_+} p_{J\cK_\ell^\bot}
= \1_{\R_-} p_{\cK_\ell} + \1_{\R_+} p_{\cK_\ell^\bot}
= \1 - q.\]
By Remark~\ref{rem:complStrucObser}(c), this implies that \(I \coloneqq i(2q-\1)\) defines a complex structure on \(L^2(\R,\cK)^\sharp\), such that \(S^\sharp\) is of pure multiplicity $N/2$ in the finite case and 
multiplicity $\infty$ if $N = \infty$. Further, 
$\cK_\ell \cap \cK_\ell^\bot= \{0\}$, so that 
Theorem~\ref{thm:standclassif} implies that $H^2(\C_+,\cK)^\sharp$ is standard in \(L^2(\R,\cK)^\sharp_I\). 
\end{prf}

We finish this subsection, by presenting some examples of complex structures of the form \(I_p \coloneqq i(2p-\1)\) with \(p\) as in {\rm(\ref{eq:p-normform})}. 

\begin{ex}{\textbf{(The case with positive spectrum)}} \\
The unitary one-parameter group $(L^2(\R,\cK)^\sharp_{I_p},S^\sharp)$ has the infinitesimal generator
\[- I_p \delta  S^\sharp = (2p-\1) M_{\Id_\R}.\]
It thus has positive spectrum if and only if $(-\infty,0) \subeq X_0$, 
which leads to $p = \1_{\R_+}$ and 
\[ I_p = i(2p-\1) = i\1_{\R_+} - i \1_{\R_-}.\]
This is precisely the complex structure discussed in Example \ref{ex:standEx}. It is the only complex structure making \(H^2(\C_+,\cK)^\sharp\) not only a standard subspace but making \((H^2(\C_+,\cK)^\sharp,S^\sharp)\) a non-degenerate positive standard pair. 
\end{ex}
\begin{ex}\label{ex:1.11}{\textbf{(Constant complex structures)}} \\
Let $\ff \subeq \cK$ be a closed complex subspace such that 
$J \ff = \ff^\bot$. 
Then the orthogonal projection $p := \1_\R p_\ff \in B(\cK)$ satisfies 
$p^\sharp = \1 - p$, so that, by Remark~\ref{rem:complStrucObser}(c), $I_p  = i(2p-\1)$  defines a complex structure on $L^2(\R,\cK)^\sharp$. Elements of the Hardy space 
$H^2(\C_+,\cK)$ can be written as 
$F = F_1 + F_2$ with $F_1 \in H^2(\C_+,\ff)$ and $F_2 \in H^2(\C_+,\ff^\perp)$, and the relation $F^\sharp = F$ is equivalent to 
$F_2 = F_1^\sharp$. Therefore 
\[ \sV = H^2(\C_+,\cK)^\sharp = \{ F_1 + F_1^\sharp \colon F_1 \in H^2(\C_+,\ff)\}, \] 
and this subspace is invariant under the constant complex structure $I_p$ since
\[I_p(F_1 + F_1^\sharp) = (I_pF_1) + (I_pF_1)^\sharp = (iF_1) + (iF_1)^\sharp \in \sV.\]
Thus, $I_p\sV = \sV$, so that $\sV$ actually 
is a complex subspace of $L^2(\R,\cK)^\sharp_{I_p}$, isomorphic to 
$H^2(\C_+,\ff)$. In particular, $\sV$ is not standard in 
$L^2(\R,\cK)^\sharp_{I_p}$, since \(\sV \cap I_p\sV = \sV \neq \{0\}\).
\end{ex}
Finally, we analyze when the condition (\ref{eq:intCond}) in Theorem~\ref{thm:standclassif} is satisfied in low dimensions:
\begin{ex}
Let $N = \dim \cK$.
\begin{enumerate}[\rm (a)]
\item If \(N=1\), then $\R = X_0 \cup X_1$, $\cK_0 = \{0\}$ and $\cK_1 = \C$, so that 
the projections $p =  \1_{X_1}$ 
are parameterized by measurable subsets $X_1 \subeq \R$ 
satisfying $\R \setminus X_1 = X_0 = - X_1$ up to sets of measure zero. The complex structure is  
\[ I_p = -i \1_{X_0} + i \1_{X_1}.\] 
Further $X_0 = - X_1$ implies that $X_0 \not=\eset$, 
so that \(0 \in L\) and thus the condition (\ref{eq:intCond}) in Theorem~\ref{thm:standclassif} is always satisfied since $\cK_0 = \{0\}$. 
\item If \(N=2\), we have $\cK = \C^2$ and a partition
\[ \R = X_0 \cup X_1 \cup X_2 \quad \mbox{ with } \quad 
X_2 = - X_0, X_1 = - X_1.\] 
If $X_0$ has positive measure, then 
$\cK_0 \cap \cK_1 \cap \cK_2 = \{0\}$ follows from $\cK_0 = \{0\}$. 
Thus, in this case, $\sV = H^2(\C_+,\cK)^\sharp$ is standard in $L^2(\R,\cK)^\sharp_{I_p}$. 

If $X_0 = \eset$, then $X_2 = - X_0 = \eset$, so that 
$X_1 = \R$ and $p = p_{\cK_1}$ with $J \cK_1 = \cK_1^\bot$. 
Then we are in the situation of Example~\ref{ex:1.11}, where 
$I_p \sV = \sV$ and $\sV$ is not standard.
\item If \(N=3\), we have $\cK = \C^3$ and a partition
\[ \R = X_0 \cup X_1 \cup X_2 \cup X_3 \quad \mbox{ with } \quad 
X_3 = - X_0, X_2 = - X_1.\] 
If $X_0$ has positive measure, then $\cK_0 \cap \cK_1 \cap \cK_2 \cap \cK_3 = \{0\}$ follows from $\cK_0 = \{0\}$. 
Thus, in this case, $\sV = H^2(\C_+,\cK)^\sharp$ is standard in $L^2(\R,\cK)^\sharp_{I_p}$.

If $X_0 = \eset$, then $X_3 = - X_0 = \eset$, so that 
\[ p = \1_{X_1} p_{\cK_1} + \1_{-X_1} p_{\cK_2} 
\quad \mbox{ with } \quad J \cK_1 = \cK_2^\bot. \]
Here $\cK_1 = \C \xi$ is one-dimensional. 
Therefore $\cK_1 \cap \cK_2 = \{0\}$ is equivalent to 
$\xi \not\in \cK_2 = J \cK_1^\bot$, which is equivalent to 
$\la \xi| J \xi \ra\not= 0$. If this is the case, then 
$\sV$ is standard; otherwise it is not. 
\end{enumerate}
\end{ex}

\subsection{Standard Subspaces as Reflection Positive Hilbert Spa\-ces} 
\label{sec:compStrGen}
In this section, we present a different approach to find complex structures on a real Hilbert space \(\cE\) making a subspace \(\cE_+ \subeq \cE\) a standard subspace. This approach no longer relies on a unitary one-parameter group but rather uses the modular data of the standard subspace. This data relates standard subspaces to so called \textit{reflection positive Hilbert spaces} defined as follows:
\begin{defn}\label{def:refPos}
A {\it reflection positive Hilbert space} is a triple $(\cE,\cE_+,\theta)$,  
consisting of a real or complex Hilbert space 
$\cE$ with an isometric involution $\theta$ and a closed subspace  
$\cE_+$ satisfying 
\begin{equation*}
\la \xi|\xi\ra_\theta := \la \xi| \theta \xi \ra \geq 0 
\quad \mbox{  for } \quad \xi \in \cE_+.
\end{equation*}
A reflection positive Hilbert space $(\cE,\cE_+,\theta)$ is called
\begin{enumerate}[\rm (a)]
\item \textit{maximally reflection positive}, if there exists no subspace \(\tilde \cE_+ \subeq \cE\) with \(\cE_+ \subsetneq \tilde \cE_+\) such that $(\cE,\tilde \cE_+,\theta)$ is reflection positive.
\item \textit{strictly reflection positive}, if \(\la \xi|\xi\ra_\theta > 0\) for every \(\xi \in \cE_+ \setminus \{0\}\).
\end{enumerate}
\end{defn} \newpage

\begin{rem}\label{rem:refpos}
If $\theta$ is an involution on the real Hilbert space $\cE$, 
then 
\[ \cE = \cE^\theta \oplus \cE^{-\theta} \quad \mbox{ for } \quad 
\cE^{\pm \theta} := \ker(\theta \mp \1).\] 
It is easy to  see that $(\cE,\cE_+,\theta)$ is reflection positive if and only if there exists a closed 
subspace $\cD(C) \subeq \cE^\theta$ and a contraction 
$C \colon  \cD(C) \to \cE^{-\theta}$ such that \(\cE_+ = \Gamma(C)\), where
\[\Gamma(C):= (\1+C)\cD(C) = \{ x + Cx \colon x \in \cD(C) \} \] 
is the graph of $C$ (cf.\ \cite[\S 2.2]{NO18}). Such a triple ($\cE,\cE_+,\theta)$ is clearly maximally reflection positive if and only if $\cD(C) = \cE^\theta$ and it is strictly reflection positive if and only if \(C\) is a strict contraction. Maximally strictly reflection positive Hilbert spaces are thus precisely the triples of the form \((\cE,\Gamma(C),\theta)\), where \(C: \cE^\theta \to \cE^{-\theta}\) is a strict contraction.
\end{rem}
Later in this subsection, we shall use the following lemma:
\begin{lem} \label{lem:strictcont} 
Let $\cE$ be a real Hilbert space and 
let $C \in B(\cE)$ be a strict contraction, i.e., $\|Cx\| < \|x\|$ for all $x \in \cE \setminus \{0\}$. 
Then $C^*$ also is a strict contraction. 
\end{lem}

\begin{prf} Let $C = UA$ be the polar decomposition of $C$, 
where
\[0 \leq A = A^*, \qquad \ker(U) = \mathrm{ran}(A)^\bot = \ker(A) = \ker(C)\]
and \(U \colon \oline{\mathrm{ran}(A)} \to \oline{\mathrm{ran}(C)}\) is isometric. Then, for every \(x \in \cE \setminus \{0\}\), we have 
\begin{equation}\label{eq:strictContIneq}
\|Ax\| = \|UAx\| = \|Cx\|< \|x\|.
\end{equation}
Next, we observe that, for every \(x \in \cE\), we have
\begin{equation}\label{eq:strictContEst}
\|C^* x\| = \|AU^* x\| 
\leq \|U^* x\|\leq \|x\|.
\end{equation}
It remains to show that equality only holds for \(x=0\). So assume that \(\|C^* x\| = \|x\|\) for some \(x \in \cE\). Then, by (\ref{eq:strictContEst}), we have
\[\|AU^* x\| 
= \|U^* x\| = \|x\|.\]
By (\ref{eq:strictContIneq}), the first equality implies \(U^*x = 0\), so by the second equality, we have \(x=0\).
\end{prf}

The following lemma relates standard subspaces
to reflection positivity.

\begin{lem} \label{lem:stdrepo}{\rm (cf. \cite[Lemma~A.2(ii)]{NOO21})}
Let \(\cH\) be a complex 
Hilbert space and let $\sV \subeq \cH$ be a standard subspace,
then $(\cH^\R,\sV,J_\sV)$ is a real maximally strictly reflection positive Hilbert space.
\end{lem}

\begin{prf}
\cite[Prop.~B.8]{NO19} implies the existence of a strict contraction 
$\tilde C: \cH^{J_\sV} \to \cH^{J_\sV}$ with 
\[\sV = (\1+ i \tilde C)\cH^{J_\sV}.\]
We next observe that, since \(J_\sV\) is anti-linear, we have \(i\cH^{J_\sV} = \cH^{-J_\sV}\), so we obtain a strict contraction \(C := i \tilde C: \cH^{J_\sV} \to \cH^{-J_\sV}\). We then have
\[\sV = (\1+ C)\cH^{J_\sV} = \Gamma(C)\]
and the statement follows by Remark~\ref{rem:refpos}.
\end{prf}

We would like to characterize real maximally strictly reflection positive Hilbert spaces that can be obtained this way. This is equivalent to the following question: Given a real maximally strictly reflection positive Hilbert space $(\cE,\Gamma(C),\theta)$, when does there exist a complex structure \(I\) on \(\cE\) such that $\sV \coloneqq \Gamma(C)$ is a standard subspace in the complex Hilbert space \(\cE_I\) with \(J_\sV = \theta\)? Clearly, since \(J_\sV\) is anti-linear, the latter condition implies \(\theta I = -I\theta\). We shall answer the above question in two steps:
\begin{enumerate}[\rm (1)]
\item For which complex structures \(I\) on \(\cE\) with \(\theta I = -I\theta\) is \(\sV = \Gamma(C) \subeq \cE_I\) a standard subspace?
\item When does \(J_\sV = \theta\) hold in \(\cE_I\)?
\end{enumerate}
To answer the first question, we start with the following definition and remark:
\begin{defn} \label{def:comp-cplx}
Let $\cE$ be a real Hilbert space and 
$\theta \in \OO(\cE)$ an involution. 
We call a complex structure $I \in \OO(\cE)$, i.e., an element with 
$I^2 = - \1$, {\it compatible} (with $\theta$) 
if $\theta I = -I \theta$, i.e., if 
$\theta$ defines a conjugation on the complex Hilbert space 
$\cE_I$.   
\end{defn}

\begin{rem}\label{rem:compStrucForm}
  Let $\cE$ be a real Hilbert space, $\theta \in \OO(\cE)$ an involution, and $I \in \OO(\cE)$ a compatible complex structure.
  Then $\cE^{-\theta} = I \cE^\theta$. Thus, the two eigenspaces 
of $\theta$ are isomorphic real Hilbert spaces. In this sense, 
we may identify~$\cE$ with $\cE^\theta \oplus \cE^\theta$. 
Then the involution $\theta$ and the complex structure \(I\) can be written 
as operator matrices 
\begin{equation}\label{eq:thetaIDef}
 \theta = \pmat{ \1 & 0 \\ 0 & -\1} \qquad \mbox{ and } \qquad 
 I = \pmat{ 0 & -\1 \\ \1 & 0}.
\end{equation}
Now, let \(\tilde I\) be any other complex structure  compatible with \(\theta\). A short calculation shows that \(\theta \tilde I = -\tilde I \theta\) is equivalent to \(\tilde I\) being of the form
\[\tilde I = \pmat{ 0 & A \\ B & 0}, \qquad A,B \in B(\cE^\theta).\]
Then \(\tilde I\) is orthogonal if and only if \(A,B \in \OO(\cE^\theta)\) and the equality \(\tilde I^2 = -\1\) holds if and only if 
\begin{equation}
  \label{eq:compstr}
 \tilde I = \pmat{ 0 & -T^{-1} \\ T & 0} \quad \mbox{ with } \quad 
T \in \OO(\cE^\theta).
\end{equation}
So, given an involution \(\theta \in \OO(\cE)\), two cases occur: 
\begin{enumerate}[\rm (1)]
\item \(\theta\) admits no compatible complex structure.
\item \(\theta\) admits a compatible complex structure. Then \(\cE \cong \cE^\theta \oplus \cE^\theta\) and the compatible complex structures are precisely the ones of the form (\ref{eq:compstr}).
\end{enumerate}
\end{rem}

\begin{thm}\label{thm:compCompStruc} Let $\cE$ be a real Hilbert space and 
$\theta \in \OO(\cE)$ an orthogonal involution that admits a compatible complex structure. Then, identifying \(\cE\) with \(\cE^\theta \oplus \cE^\theta\), 
for every strict contraction \(C \in B(\cE^\theta)\), the closed real subspace $\sV := \Gamma(C) \subeq \cE$ is a standard subspace of $\cE_I$ 
for all compatible complex structures~$I$.
\end{thm}

\begin{prf}
Consider a compatible complex structure 
$I(\xi,\eta) = (-T^{-1}\eta,T\xi)$ with $T \in \OO(\cE^\theta)$. 
Then any $(x,Cx) \in \sV \cap I \sV$ can also be written as 
$(-T^{-1}Cy, Ty)$ for some $y \in \cE^\theta$, 
so that 
\[ \|y\| = \|Ty\| = \|Cx\| \leq \|x\| = \|-T^{-1} Cy\| = \|Cy\| \leq \|y\|.\] 
We thus obtain $\|Cx\| = \|x\|$ which 
leads to $x = 0$ because $C$ is a strict contraction. 
This shows that $\sV \cap I \sV = \{0\}$. 

Next, we observe that 
\begin{equation}
  \label{eq:v1}
 \sV^\bot = \Gamma(C)^\bot 
= \{ (-C^* z,z) \colon z \in \cE^\theta\}
=: \Gamma(-C^*)_{\rm flip}.
\end{equation}
Therefore 
\[ (\sV + I \sV)^\bot 
= \sV^\bot \cap I \sV^\bot
= \Gamma(-C^*)_{\rm flip}  \cap I \Gamma(-C^*)_{\rm flip},\] 
and $-C^*$ also is a strict contraction 
by Lemma~\ref{lem:strictcont}. 
Any element in the intersection of these two spaces 
can be written as 
$(-C^* x,x) = (-T^{-1}y, -T C^* y)$ for $x,y \in \cE^\theta$. 
Now 
\[ \|x\| 
= \|T C^* y\|\leq \|y\| = \|T^{-1}y\| = \|C^* x\| \leq \|x\| \] 
shows that $\|x\| = \| C^* x\|$ and thus $x = 0$. 
We conclude that $(\sV + I \sV)^\bot = \{0\}$, 
so that $\sV + I \sV$ is dense, and this means that 
$\sV$ is standard in $\cE_I$.
\end{prf}
\begin{example}
  By Example \ref{ex:standEx}, for every real Hilbert space \(\cN\), the space
  \(\sV \coloneqq H^2(\C_+,\cN_\C)^\sharp\) is a standard subspace in the complex Hilbert space \(L^2(\R,\cN_\C)^\sharp\) with \(I = M_{i \cdot \sgn}\), and the corresponding antilinear involution is given by \((J_\sV f)(x) = i \cdot \sgn(x) \cdot f(-x)\). By Theorem~\ref{thm:compCompStruc}, \(H^2(\C_+,\cN_\C)^\sharp\) is a standard subspace in \(L^2(\R,\cN_\C)^\sharp_I\) for every complex structure \(I\) on \(L^2(\R,\cN_\C)^\sharp\) compatible with \(\theta = J_\sV\). Assuming that \(I\) commutes with the unitary one-parameter group \(S^\sharp\) defined by $(S^\sharp_t f)(x) = e^{itx} f(x)$,
in view of Section \ref{sec:compStr}, \(I\) is of the form \(I = i(2p-\1)\) for some projection-valued function \(p \in L^\infty(\R,B(\cN_\C))\) with \(p^\sharp = 1-p\). Compatibility with \(\theta = J_\sV\) is then equivalent to
\[i \sgn(x) i (2p(-x)-\1) f(-x) = (J_\sV I f)(x) = -(I J_\sV f)(x) = -i (2p(x)-\1) i \sgn(x) f(-x)\]
for every \(f \in L^2(\R,\cN_\C)^\sharp\), which is equivalent to
\( 2p(-x)-\1 = - (2p(x)-\1)\) and therefore to \(p(x) = \1-p(-x)\). Denoting by \(J_\cN\) the complex conjugation on \(\cN_\C\), we then get
\[p(x) = \1-p(-x) = \1-J_\cN p^\sharp(x) J_\cN = \1-J_\cN (\1-p(x)) J_\cN = J_\cN p(x) J_\cN.\]
The compatible structures are thus precisely the ones that commute with \(J_\cN\). Thus, by Theorem~\ref{thm:compCompStruc}, \(H^2(\C_+,\cN_\C)^\sharp\) is a standard subspace in \(L^2(\R,\cN_\C)^\sharp_I\) for every complex structure of the form \(I = M_{i(2p-\1)}\) with a projection-valued function \(p \in L^\infty(\R,B(\cN_\C))\) satisfying \(p^\sharp = 1-p\) and \([p,J_\cN] = 0\).
\end{example}

Now that we have seen that graphs of strict contractions in \(\cE \cong \cE^\theta \oplus \cE^\theta\) are standard for every compatible complex structure \(I\), it remains to answer the question for which choices of \(I\) we have \(J_\sV = \theta\). This question is answered in the following theorem:
\begin{thm}
Let $\cE$ be a real Hilbert space, $\theta \in \OO(\cE)$ an orthogonal involution, \(I \in \OO(\cE)\) a compatible complex structure, and \(C \in B(\cE^\theta)\) a strict contraction. Further, write
\[\sV := \Gamma(C) \subeq \cE^\theta \oplus \cE^\theta \cong \cE \qquad \text{and} \qquad I = \pmat{ 0 & -T^{-1} \\ T & 0}\]
for some \(T \in \OO(\cE^\theta)\) as in
{\rm Remark~\ref{rem:compStrucForm}.} Then the following are equivalent:
\begin{enumerate}[\rm(a)]
\item \(J_\sV = \theta\) in \(\cE_I\).
\item For all \(v \in \sV\) and \(w \in I\sV^\perp\), we have \(\braket*{v}{\theta v}_{\cE_I} \geq 0\) and \(\braket*{w}{\theta w}_{\cE_I} \geq 0\).
\item For all \(v \in \sV\) and \(w \in \sV^\perp\), we have \(\braket*{v}{\theta v}_{\cE_I} \geq 0\) and \(\braket*{w}{\theta w}_{\cE_I} \leq 0\).
\item $\braket*{v}{I\theta v}_\cE = 0$ for all $v \in \sV$ and $\braket*{w}{I\theta w}_\cE = 0$ for all $w \in \sV^\perp.$
\item $I\theta \sV \subeq \sV^\bot$ and $I\theta \sV^\bot \subeq \sV$.
\item \(I\theta \sV = \sV^\perp\).
\item The operator $T^{-1} C$ is skew-symmetric.
\end{enumerate}
\end{thm}

\begin{proof}
\nin (a) $\Leftrightarrow$ (b): This is precisely the statement of \cite[Lemma~A.6]{NOO21}.

\nin (b) $\Leftrightarrow$ (c): This follows immediately from the fact that, for \(w \in \sV^\perp\), we have
\[\braket*{Iw}{\theta Iw}_{\cE_I} = \braket*{Iw}{-I\theta w}_{\cE_I} = (-i)^2 \braket*{w}{\theta w}_{\cE_I} = - \braket*{w}{\theta w}_{\cE_I}.\]

\nin (c) $\Leftrightarrow$ (d): Using that $\|C\| \leq 1$, for \(x \in \cE^\theta\), by (\ref{eq:thetaIDef}), we have
\[ \la (x,Cx)| \theta(x, Cx) \ra_\cE 
= \la (x,Cx)| (x,-Cx) \ra_\cE 
= \|x\|^2 - \|C x\|^2 \geq 0\]
and
\[ \la (-C^* x,x)| \theta(-C^* x, x) \ra_\cE 
= \la (-C^* x,x)| (-C^* x, -x) \ra_\cE 
= \|C^* x\|^2 - \|x\|^2 \leq 0.\]
This implies that $\braket*{v}{\theta v}_\cE \geq 0$
for every \(v \in \sV = \Gamma(C)\), and that
$\braket*{w}{\theta w}_\cE \leq 0$
for every \({w \in \sV^\perp = \Gamma(-C^*)_{\rm flip}}\) (see (\ref{eq:v1})). 

The equivalence of (c) and (d) then follows by the fact that, for \(\xi \in \cE\), we have
\[\braket*{\xi}{\theta \xi}_{\cE_I} = \braket*{\xi}{\theta \xi}_\cE - i \braket*{\xi}{I\theta \xi}_\cE.\]

\nin (d) $\Rightarrow$ (e): This follows by polarization
because the isometric involution $I\theta$ is symmetric,
so that the form $(v,w) \mapsto \la v|I\theta w \ra_\cE$ is symmetric.

\nin (e) $\Rightarrow$ (d): Trivial.

\nin (e) $\Leftrightarrow$ (f): Follows from the fact that
  $I\theta$ is an isometric involution.

\nin (f) $\Leftrightarrow$ (g): By (\ref{eq:thetaIDef}), using the fact that \(T \in \OO(\cE^\theta)\), we have
\begin{align*}
I\theta \sV &= I\theta \Gamma(C) = I \{ (x,-Cx) \colon x \in \cE^\theta \} = \{ (T^{-1}Cx,Tx) \colon x \in \cE^\theta \}
\\&= \{ (T^{-1}CT^{-1}x,x) \colon x \in \cE^\theta \} = \Gamma(T^{-1}CT^{-1})_{\rm flip}.
\end{align*}
Since, by (\ref{eq:v1}), we have \(\sV^\perp = \Gamma(-C^*)_{\rm flip}\), this implies that \(I\theta \sV = \sV^\perp\), if and only if
\[T^{-1}CT^{-1} = -C^*,\] which is equivalent to
\[T^{-1}C = -C^*T = -(T^{-1}C)^*. \qedhere\]
\end{proof}

\appendix
\makeatletter
\@removefromreset{theor}{subsection}
\@addtoreset{theor}{section}
\renewcommand{\thetheor}{\thesection.\arabic{theor}}
\makeatother

\setcounter{theor}{0}

\section{Vector-valued \(L^p\)-Spaces}\label{sec:Lp}

In this appendix, we introduce vector-valued \(L^p\)-spaces and explain how real and complex structures naturally appear in the context of \(L^2\)-spaces over the real line.

\begin{definition}\label{def:Lp}
Let \(\cK\) be a separable Hilbert space over the field \(\K = \R,\C\).
\begin{enumerate}[\rm (a)]
\item We call a function \(f: \R \to \cK\) weakly measurable, if, for every \(v \in \cK\), the function \(\braket*{v}{f(\cdot)}: \R \to \K\) is measurable.
\item For \(1 \leq p < \infty\) and a weakly measurable function \(f: \R \to \cK\), we define
\[\left\lVert f\right\rVert_{L^p} \coloneqq \left(\int_\R \left\lVert f(x)\right\rVert_\cK^p \,dx\right)^{\frac 1p}\]
and write \(L^p(\R,\cK)\) for the quotient space of all functions with finite \mbox{\(\left\lVert \cdot \right\rVert_{L^p}\)-norm} modulo the space of those functions whose norm is zero.
\item Given two functions \(f,g \in L^2(\R,\cK)\), we define
\[\braket*{f}{g}_{L^2} \coloneqq \int_\R \braket*{f(x)}{g(x)}_\cK \,dx.\]
Endowed with this scalar product, \(L^2(\R,\cK)\) becomes a Hilbert space.
\item We call a function \(f: \R \to B(\cK)\) weak-operator measurable, if, for every \(v,w \in \cK\), the function \(\braket*{v}{f(\cdot)w}: \R \to \K\) is measurable.
\item For a weak-operator measurable function \(f: \R \to B(\cK)\), we define
\[\left\lVert f\right\rVert_{L^\infty} \coloneqq \mathrm{ess\,sup}_{x \in \R} \left\lVert f(x)\right\rVert \coloneqq \inf\left\{C \geq 0: \left\lVert f(x) \right\rVert \leq C \text{ for almost every } x \in \R\right\}\]
and write \(L^\infty(\R,B(\cK))\) for the quotient space of all functions with finite \mbox{\(\left\lVert \cdot \right\rVert_{L^\infty}\)-norm} modulo the space of those functions whose norm is zero.
\end{enumerate}
\end{definition}

With this definition, we can introduce the Fourier transform which is frequently employed throughout this paper:
\begin{definition}\label{def:Fourier}
Let \(\cK\) be a separable complex Hilbert space. We define the \textit{Fourier transform} \(\cF \in \U(L^2(\R,\cK))\) to be the unique unitary extension of the operator defined on the dense subspace \(L^1(\R,\cK) \cap L^2(\R,\cK) \subeq L^2(\R,\cK)\) by
\[(\cF f)(x) \coloneqq \frac 1{\sqrt{2\pi}} \int_\R e^{ixp} f(p) \,dp.\]
\end{definition}
Given a separable real Hilbert space \(\cN\), we can identify \(L^2(\R,\cN)\) with the subspace \(L^2(\R,1 \otimes_\R \cN)\) of all functions \(f \in L^2(\R,\cN_\C)\) for which \(f(x) \in 1 \otimes_\R \cN\) for almost every \(x \in \R\). Denoting by \(\cF\) the Fourier transform on \(L^2(\R,\cN_\C)\), it is then easy to see that the image \(\cF L^2(\R,\cN)\) is given by \(L^2 (\R ,\cN_\C)^\sharp\), the set of all \(f \in L^2 (\R ,\cN_\C)\) invariant under the involution
\begin{equation*}
f^\sharp(x) := J_\cN f(-x), \qquad x \in \R,
\end{equation*}
denoting by \(J_\cN\) the involution defined in (\ref{def:JcN}). Notice that a function \(g \in L^\infty(\R,B(\cN_\C))\) satisfies
\[M_g L^2 (\R ,\cN_\C)^\sharp \subeq L^2 (\R ,\cN_\C)^\sharp\]
if and only if \(g \in L^\infty(\R,B(\cN_\C))^\sharp\), where \(L^\infty(\R,B(\cN_\C))^\sharp\) denotes the set of functions in \(L^\infty(\R,B(\cN_\C))\) invariant under the involution
\begin{equation}\label{eq:inftySharpDef}
g^\sharp(x) \coloneqq J_\cN g(-x) J_\cN.
\end{equation}

Even though \(L^2 (\R ,\cN_\C)^\sharp\) is a real Hilbert space, there is a natural choice of a complex structure turning it into 
  a complex Hilbert space.
To this end, we observe the following: Due to the relation \(f(x) = f^\sharp(x) = J_\cN f(-x)\), a function $f \in  L^2 (\R ,\cN_\C)^\sharp$
is uniquely determined by its values on \(\R_+\). Thus, the map
\[\Phi: L^2 (\R ,\cN_\C)^\sharp \to L^2 (\R_+,\cN_\C), \quad f \mapsto \sqrt{2} f\big|_{\R_+}\]
is orthogonal and its inverse is given by
\[(\Phi^{-1}f)(x) = \begin{cases} \frac 1{\sqrt{2}}f(x) & \text{if } x > 0 \\ \frac 1{\sqrt{2}}J_\cN f(-x) & \text{if } x < 0. \end{cases}\]
While a choice of a complex structure on \(L^2 (\R ,\cN_\C)^\sharp\) is not immediately obvious, \(L^2 (\R_+,\cN_\C)\) is immediately identified as a complex Hilbert space. Thus, a natural choice of a complex structure on \(L^2 (\R ,\cN_\C)^\sharp\) is given by
\[I \coloneqq \Phi^{-1}i\Phi = M_{i \cdot \sgn}.\]
The complex Hilbert space \(L^2 (\R ,\cN_\C)^\sharp_I\) appears frequently throughout this paper.

\section{Hardy Spaces}\label{sec:Hardy}

In this section we present Hardy spaces and some of their basic properties.
We mostly work with Hardy spaces on the upper half plane \(\C_+\), but everything can analogously be done for the lower half plane \(\C_-\). We start with the definition of Hardy spaces:
\begin{definition}(\cite[Def.~5.15]{RR94})
For a holomorphic function \(f: \C_+ \to \C\), we set
\[\left\lVert f\right\rVert_{H^p} := \sup_{y > 0} \left(\int_\R \left| f(x+iy)\right|^p \,dx\right)^{\frac 1p} \quad \text{for } 1 \leq p < \infty
  \quad \mbox{ and } \quad
  \left\lVert f\right\rVert_{H^\infty} := \sup_{z \in \C_+} \left| f(z)\right|.\]
Now, for \(1 \leq p \leq \infty\), we define the \textit{Hardy space} \(H^p(\C_+)\) by
\[H^p(\C_+) := \{f: \C_+ \to \C \text{\,holomorphic} : \left\lVert f\right\rVert_{H^p} < \infty\}.\]
\end{definition}
\begin{theorem}{\rm (\cite[Cor.~5.24]{RR94})}
For \(1 \leq p \leq \infty\), the Hardy space \(H^p(\C_+)\) is a Banach space. Further, \(H^2(\C_+)\) becomes a Hilbert space when endowed with the scalar product
\[\braket*{f}{g}_{H^2} := \lim_{y \downarrow 0}
  \int_\R \overline{f(x+iy)}g(x+iy) \,dx, \qquad
  \quad f,g \in H^2(\C_+).\]
\end{theorem}
The following theorem shows that Hardy spaces can be
isometrically embedded as subspaces of the corresponding \(L^p\)-spaces:
\begin{theorem}{\rm (\cite[Cor.~5.17, Thm.~5.19, Thm.~5.23]{RR94})}
Let \(1 \leq p \leq \infty\). For every \(f \in H^p(\C_+)\), the non-tangential limit
\[f^*(x) \coloneqq \lim_{\epsilon \downarrow 0} f(x+i\epsilon)\]
exists for almost every \(x \in \R\) and defines a function \(f^* \in L^p(\R,\C)\) with \(\left\lVert f^*\right\rVert_p = \left\lVert f\right\rVert_{H^p}\). In particular, we have
\[\braket*{f}{g}_{H^2} = \braket*{f^*}{g^*}_{L^2} \quad
  \mbox{ for } \quad f,g \in H^2(\C_+).\]
\end{theorem}
This theorem shows that we have an isometric embedding
\begin{equation*}
\iota_p: H^p\left(\C_+\right) \to L^p\left(\R,\C\right), \quad f \mapsto f^*,
\end{equation*}
which one usually omits and views \(H^p\left(\C_+\right)\) as a subspace of \(L^p\left(\R,\C\right)\). Then we have the following results:
\begin{thm}\label{thm:boundvalScalar}{\rm (\cite[Thm.~5.2]{Kr18})}
Let \(1 \leq p \leq \infty\) and let $X \subeq \R$ be a measurable subset of positive Lebesgue measure. Then  the restriction map 
\[ H^p(\C_+) \to L^p(X,\C), \quad f \mapsto f^*\res_{X} \]
is injective. 
\end{thm}
\begin{thm}\label{thm:HardyFourier}{\rm (\cite[Thm.~2.1]{SS05})}
Let \(\cF\) be the Fourier transform defined in  Definition~\ref{def:Fourier}. Then
\[\cF L^2(\R_+,\C) = H^2(\C_+).\]
\end{thm}
We now define vector- and operator-valued Hardy spaces:
\begin{definition}\label{def:HardyP}
Let \(\cK\) be a complex Hilbert space. We define
\[H^2(\C_+,\cK) \coloneqq \{f \in L^2(\R,\cK): \forall v \in \cK: \braket*{v}{f(\cdot)} \in H^2(\C_+)\}\]
and
\[H^\infty(\C_+,B(\cK)) \coloneqq \{f \in L^\infty(\R,B(\cK)): \forall v,w \in \cK: \braket*{v}{f(\cdot)w} \in H^\infty(\C_+)\}.\]
\end{definition}
Taking scalar products with vectors in \(\cK\),
Theorems~\ref{thm:HardyFourier} and \ref{thm:boundvalScalar} immediately yield the following:

\begin{thm}\label{thm:HardyVector}
Let \(\cK\) be a complex Hilbert space. Then the following assertions hold:
\begin{enumerate}[\rm (a)]
\item \(\cF L^2(\R_+,\cK) = H^2(\C_+,\cK)\).
\item The restriction map \(H^2(\C_+,\cK) \to L^2(X,\cK), \, f \mapsto f\res_{X}\) is injective for every measurable subset \(X \subeq \R\) of positive Lebesgue-measure.
\item The restriction map \(H^\infty(\C_+,B(\cK)) \to L^\infty(X,B(\cK)), \, f \mapsto f\res_{X}\) is injective for every measurable subset \(X \subeq \R\) of positive Lebesgue-measure.
\end{enumerate}
Corresponding statements hold for the lower half-plane \(\C_-\).
\end{thm}
On \(L^2(\R,\cK)\), the algebra \(L^\infty(\R,B(\cK))\) acts by multiplication operators. The following lemma answers the question which of these multiplication operators preserve the Hardy space \(H^2(\C_+,\cK) \subeq L^2(\R,\cK)\):
\begin{lemma}{\rm (\cite[Lem.~B.1.8(d)]{Sch26})}\label{lem:HardyInclusion}
  Let \(\cK\) be a complex Hilbert space and consider a function \(f \in L^\infty(\R,B(\cK))\).
  Then \(M_f H^2(\C_+,\cK) \subeq H^2(\C_+,\cK)\) is equivalent to
 \(f \in H^\infty(\C_+,B(\cK))\).
\end{lemma}

After discussing Hardy spaces on the simply connected domain \(\C_+\), we now use the Riemann mapping theorem
to define Hardy spaces on general simply connected domains. 

\begin{definition}{\rm(cf. \cite[App.~B]{ANS22} and \cite[Sec.~2]{ANS25})} \label{def:hardy-gen}
Let \(\Omega \subeq \C\) be a proper simply connected domain with smooth boundary. For \(1\leq p \leq \infty\), set
\[L^p(\partial \Omega,\C) := L^p(\partial \Omega,\C,\mu),\]
where \(\mu\) is the natural one-dimensional length measure on \(\partial \Omega\). We choose a biholomorphic map $\psi \colon \Omega \to \C_+$. The existence of such maps follows 
from the Riemann Mapping Theorem. Such a map $\psi$ automatically extends almost everywhere smoothly to the boundary by \cite[Thm.~8.11]{Ra86}.  Further, since \(\Omega\) is simply connected, there exists a holomorphic square root \(\sqrt{\psi'}\) of \(\psi'\). Then the map 
\begin{equation*}
\Gamma_\psi \colon L^2(\R,\C) \to L^2(\partial\Omega,\C), \quad 
f \mapsto \sqrt{\psi'} \cdot \left(f \circ \psi\right) 
\end{equation*}
is unitary. We set
\[H^2(\Omega) \coloneqq \Gamma_\psi(H^2(\C_+)) \subeq L^2(\partial\Omega,\C).\]
This is well-defined because the group 
$\Aut(\C_+)$ of biholomorphic automorphisms of $\C_+$ acts unitarily 
on the Hilbert space $H^2(\C_+)$ by $\Gamma_\psi(f) := \sqrt{\psi'}
\cdot (f \circ \psi)$. Note  that, since a function \(f \in H^2(\C_+)\) is (the boundary value of a) holomorphic on \(\C_+\), the elements of \(H^2(\Omega)\) are (boundary values of) holomorphic functions on \(\Omega\).

In a similar fashion, we consider the isometry
\begin{equation*}
\tilde \Gamma_\psi \colon L^\infty(\R,\C) \to L^\infty(\partial\Omega,\C), \quad 
f \mapsto f \circ \psi
\end{equation*}
and set
\[H^\infty(\Omega) \coloneqq \tilde \Gamma_\psi(H^\infty(\C_+)) \subeq L^\infty(\partial\Omega,\C).\]
Note that, by arguments similar to those above, this is well defined. In fact, one can identify \(H^\infty(\Omega)\) with the space of all bounded holomorphic functions on \(\Omega\).

Finally, given a complex Hilbert space \(\cK\), we define
\[H^2(\Omega,\cK) \coloneqq \{f \in L^2(\partial \Omega,\cK): \forall v \in \cK: \braket*{v}{f(\cdot)} \in H^2(\Omega)\}\]
and
\[H^\infty(\Omega,B(\cK)) \coloneqq \{f \in L^\infty(\partial \Omega,B(\cK)): \forall v,w \in \cK: \braket*{v}{f(\cdot)w} \in H^\infty(\Omega)\}\]
with \(L^2(\partial \Omega,\cK)\) and \(L^\infty(\partial \Omega,B(\cK))\) being defined as in Definition~\ref{def:Lp}, replacing the domain~\(\R\) with \(\partial \Omega\).
\end{definition}
\begin{remark}\label{rem:GammaPsi}
Considering the maps
\begin{equation*}
\Gamma_\psi^\cK \colon L^2(\R,\cK) \to L^2(\partial\Omega,\cK), \quad 
f \mapsto \sqrt{\psi'} \cdot \left(f \circ \psi\right) 
\end{equation*}
and
\begin{equation*}
\tilde \Gamma_\psi^\cK \colon L^\infty(\R,B(\cK)) \to L^\infty(\partial\Omega,B(\cK)), \quad 
f \mapsto f \circ \psi,
\end{equation*}
one readily verifies that
\[H^2(\Omega,\cK) = \Gamma_\psi^\cK(H^2(\C_+,\cK)) \subeq L^2(\partial\Omega,\cK)\]
and
\[H^\infty(\Omega,B(\cK)) = \tilde \Gamma_\psi^\cK(H^\infty(\C_+,B(\cK))) \subeq L^\infty(\partial\Omega,B(\cK)).\]
Further, for \(f \in L^2(\R,\cK)\) and \(g \in L^\infty(\R,B(\cK))\), we have
\[\Gamma_\psi^\cK(M_g f) = M_{\tilde \Gamma_\psi^\cK g} \big(\Gamma_\psi^\cK
  f\big).\]
\end{remark}

\section{Tools from Representation Theory} 
\label{app:1} 

For a proof of the following theorem, we refer to \cite{Nel69} or \cite{Ha57}. 
It provides, in particular, a classification of self-adjoint 
operators up to unitary equivalence, hence, by Stone's Theorem, 
a classification of unitary one-parameter groups. 

\begin{thm}
  \label{thm:class2} {\rm(Structure Theorem for Spectral Measures)}  
Let $(X,\fS)$ be a measurable space and 
$(P,\cH)$ be a spectral measure on the separable 
Hilbert space~$\cH$. Then there exist pairwise disjoint subsets 
$E_n \in \fS$ for $n \in \N \cup \{ \infty\}$ and finite measures 
$\mu_n$ on $(X,\fS)$ with $\mu_n(X\setminus E_n) = 0$, 
such that the spectral measure $P$ is unitarily equivalent to the 
canonical spectral measure on 
\[ \Bigg(\hat\bigoplus_{n \in \N} L^2(X, \mu_n)^{\oplus n}\Bigg)
 \oplus  L^2(X, \mu_\infty)^{\oplus \infty},\] 
where $\cK^{\oplus \infty} := \ell^2(\N,\cK)$. 
Another such spectral measure $P'$ with measures $\mu_n'$ 
is unitarily equivalent to $P$ if and only if 
$[\mu_n] = [\mu_n']$ for $n \in \N \cup \{\infty\}$. 
In particular, the measure classes $[\mu_n]$ are uniquely determined by~$P$.
\end{thm}

The measure $\mu_n$ represents the part of $P$ which occurs 
in $(P,\cH)$ with ``multiplicity $n$''.

\end{document}